\documentclass[11pt,reqno]{amsart}
\usepackage[a4paper,textwidth=160mm,textheight=253mm,
            headheight=14pt,headsep=15pt,centering]{geometry}
\usepackage{amssymb,mathtools}
\usepackage{microtype}
\usepackage[hidelinks,bookmarksnumbered]{hyperref}
\hypersetup{pdftitle={A mixed cubic trace for short Dirichlet polynomials},
  pdfsubject={Large values and fifth moments of short Dirichlet polynomials over number fields},
  pdfauthor={Tianze Wang and Xin LI}}
\AtBeginDocument{%
  \setlength{\abovedisplayskip}{7pt plus 2pt minus 2pt}%
  \setlength{\belowdisplayskip}{7pt plus 2pt minus 2pt}%
  \setlength{\abovedisplayshortskip}{1pt plus 2pt}%
  \setlength{\belowdisplayshortskip}{4pt plus 2pt minus 1pt}}
\allowdisplaybreaks[2]
\numberwithin{equation}{section}
\newtheorem{thm}{Theorem}
\newtheorem{lem}{Lemma}[section]
\newtheorem{prop}[lem]{Proposition}
\newtheorem{cor}[lem]{Corollary}

\newcommand{\OO}{\mathcal O}
\newcommand{\R}{\mathbb R}
\newcommand{\C}{\mathbb C}
\newcommand{\Q}{\mathbb Q}
\newcommand{\Z}{\mathbb Z}
\newcommand{\N}{\mathrm N}
\newcommand{\B}{\mathcal B}
\newcommand{\W}{\mathcal W}
\newcommand{\Om}{\Omega}
\newcommand{\fa}{\mathfrak a}
\newcommand{\fb}{\mathfrak b}
\newcommand{\fc}{\mathfrak c}
\newcommand{\fd}{\mathfrak d}
\newcommand{\fg}{\mathfrak g}
\newcommand{\fp}{\mathfrak p}
\newcommand{\fq}{\mathfrak q}
\newcommand{\fD}{\mathfrak D}
\newcommand{\fL}{\mathfrak L}
\newcommand{\ind}{\mathbf1}
\newcommand{\Tr}{\operatorname{Tr}}
\newcommand{\tr}{\operatorname{tr}}
\newcommand{\sgn}{\operatorname{sgn}}
\newcommand{\eK}{\mathrm e_K}
\newcommand{\eps}{\varepsilon}
\newcommand{\dd}{\,\mathrm d}
\newcommand{\as}{\asymp}
\newcommand{\ls}{\preccurlyeq}
\newcommand{\Gram}{\mathsf K}
\newcommand{\bR}{\mathbf R}
\newcommand{\bS}{\mathbf S}
\newcommand{\bU}{\mathbf U}
\newcommand{\bH}{\mathbf H}
\newcommand{\bT}{\mathbf T}
\newcommand{\op}{\mathrm{op}}
\newcommand{\ol}{\overline}
\newcommand{\Kl}{K_\infty}
\newcommand{\la}{\Lambda_K}
\newcommand{\muk}{\mu_K}
\newcommand{\fvol}{\mathcal U}
\newcommand{\AX}{\mathcal X}
\newcommand{\fh}{\mathfrak h}
\newcommand{\fm}{\mathfrak m}

\newcommand{\fA}{\mathfrak A}
\newcommand{\bZ}{\mathbf Z}
\newcommand{\bK}{\mathbf K}
\newcommand{\bY}{\mathbf Y}
\newcommand{\brho}{\boldsymbol\rho}
\newcommand{\Amat}{\mathsf A}
\newcommand{\Cmat}{\mathsf C}
\newcommand{\Fmat}{\mathsf F}
\newcommand{\Tmat}{\mathsf T}
\newcommand{\Bup}{B_+}
\newcommand{\Ginf}{G\times\Kl^\times}
\newcommand{\dmu}{\mathrm d\mu}
\newcommand{\mx}{\mathcal T}
\newcommand{\pubdoi}[1]{\href{https://doi.org/#1}{\nolinkurl{#1}}}
\newcommand{\arx}[1]{\href{https://arxiv.org/abs/#1}{arXiv\ \nolinkurl{#1}}}

\title[A mixed cubic trace for short Dirichlet polynomials]{A mixed cubic trace for short Dirichlet polynomials}

\author{Xin Li}
\author{Tianze Wang}
\address{Institute of Mathematics, Henan Academy of Sciences,
 Zhengzhou, Henan, 450046, China.}
 \email{lixinmath9706@hnas.ac.cn}
\email{wtz@ncwu.edu.cn}

\date{}

\begin{document}
\begin{abstract}
We bound the number of large values of short Dirichlet polynomials
on fractional ideals of a fixed number field. Over $\Q$ put
$\B=qT$, $T\ge1$. If
\[
 \left|L^{-1/2}\sum_{L<m\le2L} b_m\chi(m)m^{it}\right|\ge V>0,
 \qquad |b_m|\le1,
\]
at $R$ pairs $(\chi,t)$ with $\chi\bmod q$, $|t|\le T$ and
$1$-separated ordinates for each $\chi$, then
\[
 RV^6\ll_\eps \B^\eps\bigl(L^2V^2+\B^{3/4}L\bigr),
 \qquad \B^{3/8}\le L\le\B^{1/2}.
\]
The first term may be omitted if $R\ge L$ or $V\le\B^{1/8}$.
A mixed cubic trace couples the polynomial with its square.
We deduce a fifth moment bound of $\B^{43/40+\eps}$ at $L=\B^{2/5}$
and the exponent $63/80$ for exponential sums over primes up to $X$
at reduced fractions of denominator $\as\sqrt X$.
\end{abstract}
\maketitle

\section{Introduction}
Let $q$ be a positive integer, $T\ge1$ and $\B=qT$. Put
\[
 D(t,\chi)=\frac1{\sqrt L}\sum_{L<m\le2L}b_m\chi(m)m^{it},
 \qquad |b_m|\le1,\quad \chi\bmod q,\quad |t|\le T .
\]
Suppose $|D|\ge V>0$ at $R$ pairs $(\chi,t)$, the ordinates for
each character being at least one apart. The characters need not
be primitive.

The classical argument of Montgomery \cite{Mont} and Huxley
\cite{HuxLV}, adapted to a frequency grid in Lemma~\ref{elementary},
gives either $RV^2\ll_\eps\B^\eps L$ or $RV^6\ll_\eps\B^{1+\eps}L$.
Our main result, Theorem~\ref{lv}, gives
\[
 R\ll_\eps\B^\eps\left(\frac{L^2}{V^4}
                     +\frac{\B^{3/4}L}{V^6}\right)
 \qquad(\B^{3/8}\le L\le\sqrt\B).
\]
If $R\ge L$ or $V\le\B^{1/8}$, the second term alone suffices.
The gain of $\B^{1/4}$ in the bound for $RV^6$ comes from the
mixed cubic trace estimate of Theorem~\ref{traceprop}.

At $L=\B^{2/5}$ the mean value theorem applied to $D^2$ and $D^3$
gives $\B^{1+\eps}$ and $\B^{6/5+\eps}$ for the fourth and sixth
moments, respectively, and hence $\B^{11/10+\eps}$ for the fifth.
We obtain
\begin{equation}\label{intro5}
 \sum_{\chi\bmod q}\int_{-T}^T |D(t,\chi)|^5\dd t
 \ll_\eps\B^{43/40+\eps}\qquad(L=\B^{2/5}).
\end{equation}
For $q=1$ this saves $1/200$ in the exponent over the bound
$T^{27/25+\eps}$ obtained by applying the large values theorem
of Guth and Maynard \cite{GM} to $D^2$ (Section~\ref{comparison}).

\subsection{The main theorem}
Let $K$ be a fixed number field of degree $n$ with $r_1$ real embeddings and $r_2$  of complex embeddings, and let  $\OO$ be its ring of integers. Denote the absolute
ideal norm by $\N$, extending it to fractional ideals.
Taking one embedding from each conjugate pair, write
\[
 \Kl=\prod_{v\mid\infty}K_v=\R^{r_1}\times\C^{r_2},
 \qquad d_v=[K_v:\R],\qquad d=r_1+r_2 .
\]
Put $\nu(u)=\prod_v|u_v|^{d_v}$ and $\Kl^\times=\{u:\nu(u)>0\}$.
Thus $\nu(x)=|\mathrm N_{K/\Q}(x)|$ for $x\in K$.
We take products, quotients and inequalities of scale vectors
componentwise.

Two features of prime sums over $K$ dictate the form of our
theorem. A principal ideal may have nonprincipal factors, and
an additive character may distinguish generators of the same
ideal. We therefore sum over elements of fractional ideals and
allow characters nontrivial on the units.

For a nonzero integral ideal $\fq$ write
\[
 Q=\N\fq,\qquad G=(\OO/\fq)^\times,\qquad \phi(\fq)=|G|.
\]
For a nonzero fractional ideal $\fc$ choose $0\ne s_\fc\in\fc$
whose image generates $\fc/\fq\fc$ over $\OO/\fq$. This is possible
by the Chinese remainder theorem. We define the residue coordinate
$[u]_\fc$ of $u\in\fc$ by
\[
 u\equiv s_\fc[u]_\fc\pmod{\fq\fc},\qquad [u]_\fc\in\OO/\fq .
\]
Extend characters by zero on nonunits. For $\fq=\OO$ we use the
constant character.

For $\omega=(\chi,\lambda,m,t)$ with $\chi\in\widehat G$,
$\lambda\in(\Z/2\Z)^{r_1}$, $m\in\Z^{r_2}$ and $t\in\R^d$, set
\[
 \begin{aligned}
 \vartheta_\omega(u)&=
 \prod_{v\ \mathrm{real}}\sgn(u_v)^{\lambda_v}
 \prod_{v\ \mathrm{complex}}(u_v/|u_v|)^{m_v}
 \prod_v|u_v|^{it_v},\\
 \xi_\omega(x,u)&=\chi(x)\vartheta_\omega(u).
 \end{aligned}
\]
For $U_v\ge1$, let $\Omega_{\R}(\bU)$ consist of the indices
with $|t_v|,|m_v|\le U_v$, taking $m_v=0$ at real places. Write
\[
 \fvol=\nu(\bU),\qquad \B=Q\fvol .
\]

For positive scales $\bS$ consider
\begin{equation}\label{poly}
 D(\omega)=\frac1{\sqrt L}
 \sum_{0\ne u\in\fc} b_u\,\xi_\omega([u]_\fc,u/\bS),
 \qquad L=\frac{\nu(\bS)}{\N\fc}\ge1 .
\end{equation}
We call $L$ the length of $D$ and assume $b_u=0$ unless
$c_0\le |u_v|/S_v\le c_1$ for all $v$, with $0<c_0<c_1$ fixed.

\begin{thm}\label{lv}
Suppose $1\le L\le\sqrt\B$ and $|b_u|\le1$ in \eqref{poly}.
Let $\W\subset\Omega_{\R}(\bU)$ have cardinality $R$, with the
$t$-vectors $1$-separated in the sup norm for each $(\chi,\lambda,m)$.
If $|D|\ge V>0$ on $\W$, then
\begin{equation}\label{lvbound}
 R V^6\ll_{K,c_0,c_1,\eps}(2\B)^\eps
 \left(L^2 V^2+\B^{3/4}L+
       \B\min\{V^2,L^{2/3}V^{-2}\}\right).
\end{equation}
If $R\ge L$ or $V\le\B^{1/8}$, the term $L^2 V^2$
in \eqref{lvbound} may be omitted. In particular, in either case
\begin{equation}\label{lvshort}
 R V^6\ll_{K,c_0,c_1,\eps}(2\B)^\eps
 \left(\B^{3/4}L+\B L^{1/3}\right).
\end{equation}
The bounds are uniform in $\fq,\fc,\bS,\bU$. Any fixed positive
separation is allowed, with the constants also depending on it.
\end{thm}

For $K=\Q$ take $\fc=\Z$, $\fq=(q)$, $s_\fc=1$, $S=L$ and $U=T$.
Restricting \eqref{poly} to $L<m\le2L$ gives $L^{-it}D(t,\chi)$.
The bound stated above follows since
$\min\{V^2,L^{2/3}V^{-2}\}\le L^{1/3}$ and
$\B L^{1/3}\le\B^{3/4}L$ for $L\ge\B^{3/8}$.

To deduce \eqref{intro5}, let $L=\B^{2/5}$ and restrict attention
to a level $V\le|D|<2V$. Combining Theorem~\ref{lv} with the
fourth moment bound $RV^4\ll_\eps\B^{1+\eps}$ gives
\[
 RV^5\ll_\eps\B^\eps\left(L^2V+
       \min\{\B V,\B^{3/4}L/V\}\right).
\]
The first term is $\ll L^{5/2}=\B$. The minimum is largest at
$V=\B^{3/40}$, where it equals $\B^{43/40}$. Summing over dyadic
levels and averaging over translates of $\Z$ gives \eqref{intro5}.
Corollary~\ref{fifth} treats all $1\le L\le\sqrt\B$, and
Corollary~\ref{heckefifth} treats Hecke characters at $L=\B^{2/5}$.

The critical height of the unnormalized sum is $\sqrt L V=L^{11/16}$.
Even under the Lindel\"of hypothesis for Dirichlet $L$-functions,
the row sum argument in Section~\ref{comparison} requires a height
of $L^{3/4+\delta}$ for fixed $\delta>0$.

\subsection{The mixed cubic trace}
Guth and Maynard \cite{GM} introduced the cubic trace method for
large values. Chen, Gupta and Li \cite[Theorem~1.1]{CGL} treat
primitive characters at lengths at least $(qT)^{2/3}$.
At $L=(qT)^{2/5}$ their estimate applies to $D^2$.
The main step in our proof of Theorem~\ref{lv} is to estimate a
single trace involving both $D$ and $D^2$.

On $V\le |D|<2V$, multiplication by $D/V$ has norm at most two
and carries $D$ to $D^2/V$. Multiplying both polynomials by the
same character value at $h$ preserves this relation. As $h$ ranges
over an annulus of length $H$, the two families have lengths
$J=LH$ and $M=LJ$.

Write $\Cmat$ for the Gram matrix of length $J$ and $\Amat$
for that of length $M$ with its zero frequency removed. Put
$\Fmat=\operatorname{diag}(w|D|^2)$ for a smooth cutoff $w$ and
$\Tmat=\operatorname{diag}(s)$. In the notation of
Section~\ref{amplification}, Theorem~\ref{traceprop} gives
\[
 \mx=\tr(\Fmat\Amat\Tmat\Cmat\Tmat^*\Amat)
 \ll_\eps (2\B)^\eps
 \bigl(\B^2L\|s\|_2^2+J\B^{3/2}\|s\|_{4/3}^2\bigr)
 \qquad(L\le J\le\sqrt\B).
\]
The estimate holds for every $s$. To see its force, take
$L=\B^{2/5}$ and, for large $\B$, choose $H=\B^{1/10}$ so that
$J=\sqrt\B$. Put $s=\ind_\W D/V$ for a level $\W$ of $R$ grid
points. For $R\le L^2$ we have
$\|s\|_{4/3}^2\le\sqrt R\|s\|_2^2\le4LR$, whence
$\mx\ll_\eps\B^{2+\eps}LR$. This includes the critical height
$V=\B^{3/40}$ since the fourth moment gives
$R\ll_\eps\B^{7/10+\eps}$ there.

For the lower bound we restrict the first index of the trace to
$\W$. Summing over the common multipliers gives either
$RV^4\ll_\eps\B^\eps M$ or $H(RV^4)^3\ll_\eps\B^\eps\mx$
(Lemma~\ref{lower}). In the latter case, for $R\le L^2$ we obtain
\[
 (RV^6)^2\ll_\eps \B^{2+\eps}L/H=\B^{3/2+\eps}L^2 .
\]
In the former case $M=\sqrt\B L$ gives the same conclusion for
$V\le\B^{1/8}$. Section~\ref{tracesection} treats all levels.

For the upper bound we sum over the full support of $w$.
After Poisson summation the two variables $u,v$ of $|D|^2$
and three dual variables $a,b,c$ enter through the quotient
\[
                   -\frac{av+cu}{bu}=-\frac jk .
\]
When the common ideal divisor of $j,k$ is small, we use the
spacing of distinct quotients. When it is large, we fix the
divisor and the numerator $j$ before taking a fourth moment.
It then suffices to count products $k_1k_2$ of denominators.
A congruence and a bound at infinity separate distinct products,
and the divisor bound controls their multiplicities
(Proposition~\ref{count}).

\subsection{Five factors modulo a prime}
For a prime $p$, $p\nmid a$ and $L=p^{2/5}$, the finite fifth
moment of Corollary~\ref{fifth} gives
\begin{equation}\label{introfinite}
 \left|\sum_{L<n_1,\ldots,n_5\le2L}
 b_1(n_1)\cdots b_5(n_5)\,
 e\left(\frac{a n_1\cdots n_5}{p}\right)\right|
 \ll_\eps p^{63/40+\eps},
 \qquad |b_i(n)|\le1,
\end{equation}
where $e(t)=\exp(2\pi it)$. Expand the additive character in
multiplicative characters and apply H\"older's inequality to the
five factors. Grouping two variables against three gives
$p^{8/5+\eps}$ by Cauchy's inequality. Applying
\cite[Theorem~1.1]{CGL} to the squares gives $p^{19/12+\eps}$
(Section~\ref{finite}). Corollary~\ref{five} allows ideal moduli,
fixed nonzero powers of the variables and a class of functions
that includes normalized hyper-Kloosterman sums.

\subsection{Exponential sums over primes}
Let $\Lambda$ denote the von Mangoldt function and put
\[
 S(\alpha)=\sum_{m\le X}\Lambda(m)e(\alpha m),\qquad X\ge2.
\]
For any real $\alpha$, Dirichlet's approximation theorem gives
\[
 \alpha=h/q+\beta,\quad (h,q)=1,\quad 1\le q\le\sqrt X,\quad
 |\beta|\le(q\sqrt X)^{-1},\qquad B=q\max(1,X|\beta|).
\]
For every such approximation we obtain
\begin{equation}\label{rational}
 |S(\alpha)|\ll_\eps X^\eps
    \left(\frac X{\sqrt B}+X^{3/5}B^{3/8}\right).
\end{equation}
The classical estimate of Vinogradov and Vaughan \cite{V,Vbook,Vin}
has $X^{4/5}$ as its second term. Kumchev \cite[Theorem~2]{Kum}
obtained $X^{11/20}B^{1/2}$ in its place and Maynard, Pandey and
Radziwi{\l}{\l} \cite[Theorem~1.1]{MPR} obtained $X^{19/24}$.
For $B=X^b$, \eqref{rational} improves on these estimates when
$9/20<b\le1/2$. At $B=\sqrt X$ the second term is $X^{63/80}$,
a saving of $1/240$ in the exponent over $19/24$.

\subsection{Prime sums on ideal lattices}
Define the trace character by
\[
 \eK(u)=e(\Tr_\infty u),\qquad
 \Tr_\infty u=\sum_{v\ \mathrm{real}}u_v+
               2\sum_{v\ \mathrm{complex}}\Re u_v .
\]
This agrees with $e(\Tr_{K/\Q}u)$ on $K$. Let $\fD$ be the
different of $K$.
For a nonzero fractional ideal $I$, positive scales $\bR$
and $z\in\Kl$, put
\[
 X=\frac{\nu(\bR)}{\N I}\ge2,\qquad
 S_I(W;z,\bR)=
 \sum_{0\ne x\in I}\la((x)I^{-1})W(x/\bR)\eK(zx).
\]
Here $\la(\fp^j)=\log\N\fp$ for $\fp$ prime and $j\ge1$, and
$\la$ vanishes otherwise. The ideals $(x)I^{-1}$ belong to the class
$[I]^{-1}$. For the use of sums over prime elements in additive
problems see Mitsui \cite{MI,MII}.

Write $z=a+\eta$ with $a\in K$. Let $\fq$ be the conductor of
$x\mapsto\eK(ax)$ on $I$, and put
\[
 \begin{aligned}
 \fq=\fq_I(a)&=\{b\in\OO:baI\subset\fD^{-1}\},&
 Q&=\N\fq,\\
 T_v&=\max(1,R_v|\eta_v|),&
 B=B_z(a)&=Q\nu(\bT).
 \end{aligned}
\]
By Lemma~\ref{approx} we may choose $a$ so that $B\ll_K\sqrt X$.

\begin{cor}\label{main}
Fix $K$, $C\ge1$ and $\eps>0$. Suppose $B\le C\sqrt X$.
\begin{enumerate}
\item[\textup{(i)}] If $W\in C_c^\infty(\Kl)$, then
\begin{equation}\label{fine}
 |S_I(W;z,\bR)|\ll_{K,C,W,\eps}
 X^\eps\left(\frac X{\sqrt B}+
 X^{3/5}B^{3/8}\right).
\end{equation}
We may multiply $W(u)$ by $\prod_{v\ \mathrm{real}}\ind_{J_v}(u_v)$,
uniformly in the intervals $J_v$, open, closed or half-open.
\item[\textup{(ii)}] Let $\mathcal R$ be a product of intervals
at the real places and rectangles at the complex places, in
$\{u:|u_v|\le C_0\ \text{for all }v\}$ for fixed $C_0$. Then
\begin{equation}\label{sharp}
 |S_I(\ind_{\mathcal R};z,\bR)|\ll_{K,C,C_0,\eps}
 X^\eps\left(\frac X{\sqrt B}+X^{63/80}\right).
\end{equation}
The orientations and boundary conventions are arbitrary.
A fixed smooth multiplier is allowed, with the constant depending on it.
\end{enumerate}
Both bounds are uniform in $I$ and the aspect ratios of $\bR$.
They hold also with $\la(\fa)$ replaced by either
$\ind_{\fa\ \mathrm{prime}}\log\N\fa$ or $\ind_{\fa\ \mathrm{prime}}$.
\end{cor}

In particular, \eqref{fine} holds for sharp boxes when $K$ is
totally real. Taking $K=\Q$, $I=\Z$, $R=X$ and the interval
$(0,1]$, with $W=1$ on $[0,1]$, gives \eqref{rational}.

Under the Riemann hypothesis for Dirichlet $L$-functions the
explicit formula gives $|S(\alpha)|\ll_\eps X^\eps(X/B+\sqrt{XB})$,
hence the exponent $3/4$ at $B=\sqrt X$ (see \cite{MPR}).
Over a number field the expansion may also involve Hecke characters of infinite
order, such as $(z)\mapsto(z/|z|)^{4k}$ on $\Q(i)$ for
$0\ne k\in\Z$. Our argument uses no zero estimates.

\subsection{The critical factorization}
The length $L=\B^{2/5}$ in \eqref{intro5} arises naturally in
\eqref{rational}. At $B=\sqrt X$, Heath--Brown's identity \cite{HB}
may give five factors each of length $X^{1/5}=B^{2/5}$. Expanding
the additive character leads to a mean of five Dirichlet
polynomials with $qT=B$. Their normalization and the Fourier
coefficients supply the factor $(X/B)^{1/2}$. Grouping two factors
against three gives lengths $B^{4/5}$ and $B^{6/5}$ and a bound
of $X^{4/5+\eps}$. By H\"older's inequality and \eqref{intro5}
the contribution is at most $X^\eps$ times
\[
                   (X/B)^{1/2}B^{43/40}=X^{63/80}.
\]

For equal lengths Maynard, Pandey and Radziwi{\l}{\l}
\cite[Lemmas~3.7--3.9]{MPR} use two pairs and a single factor.
For unequal lengths we apply Theorem~\ref{lv} to the three
shortest factors separately. Let $D_i$ have lengths
$L_1\le\cdots\le L_5$ with $L_1\cdots L_5\as X$. Suppose
$|D_i|\as V_i$ at the same $R$ pairs $(\chi,t)$, $|t|\le T$,
with ordinates $1$-separated for each character. Write $Z=R\prod_i V_i$. Then
\begin{equation}\label{bridge}
 Z^6=(RV_1^6)(RV_2^6)(RV_3^6)\bigl(R(V_4V_5)^2\bigr)^3 .
\end{equation}
Suppose $L_4L_5\ll B$ and suppress factors $X^{o(1)}$.
The second moment gives $R(V_4V_5)^2\ll B$. If
$RV_i^6\ll B^{3/4}L_i$ for $i\le3$, we obtain
\[
 Z\ll B^{7/8}(L_1L_2L_3)^{1/6}\ll B^{7/8}X^{1/10}.
\]
Here $L_1L_2L_3\ll X^{3/5}$ by the ordering. Multiplying by
$(X/B)^{1/2}$ gives the second term of \eqref{rational}.

To see how the last term of \eqref{lvbound} is handled, take
$B=\sqrt X$. Section~\ref{product} reduces the five-factor case to
$L_4L_5\ll X^{17/40}$ and $R>\sqrt B$. Each $L_i$ is then
$\gg X^{3/20}=B^{3/10}$. Pairing the other four factors gives
$Z\ll BV_i$. Hence if $Z>B^{43/40}$, then $V_i\gg B^{3/40}$ and
\[
 B^{1/4}V_i^{-2}\ll B^{1/10}\ll L_i^{1/3}.
\]
Thus $BL_i^{2/3}V_i^{-2}\ll B^{3/4}L_i$. Since $R\ge L_i$ for
$i\le3$ and large $X$, Theorem~\ref{lv} gives precisely the three
estimates required above.

\section{Ideal lattices}\label{lattices}
We write $A\ls D$ if $A\ll_\eps\AX^\eps D$ for every $\eps>0$.
Here $\AX=2\B$ in the large values problem and $\AX=X$ in the
application to primes. The lengths, conductor norms and frequency
volumes under consideration are bounded by fixed powers of $\AX$.
Implied constants may depend on $K$, the fixed annuli and weights,
the frequency spacing, the grid parameter $P$ and the moment orders.
In an alternative involving $\ls$, the choice of the bound may
depend on $\eps$ as well as on the parameters.

\subsection{Duality and counting}
For $\eK(u\xi)$ the self-dual measure $\dd u$ is Lebesgue measure
at real places and twice Lebesgue measure at complex places.
Put $c_K=|\operatorname{disc} K|^{1/2}$. Since
$\fD^{-1}=\{y\in K:\Tr_{K/\Q}(y\OO)\subset\Z\}$, the trace
dual of a nonzero fractional ideal $\fc$ and its covolume satisfy
\begin{equation}\label{dual}
 \fc^\vee=\fD^{-1}\fc^{-1},\quad
 \operatorname{covol}(\fc)=c_K\N\fc,\quad
 \nu(x)\ge\N\fc\quad(0\ne x\in\fc).
\end{equation}
The inequality follows since $(x)\fc^{-1}$ is integral.
For these facts and the unit theorem see \cite[Chapter~I]{Neu}.

\begin{lem}\label{latticecount}
Let $L=\nu(\bS)/\N\fc$ and
$\mathcal C(\fc,\bS)=\{0\ne x\in\fc:|x_v|\le S_v\ \forall v\}$.
This set is empty if $L<1$. For $L\ge1$ we have
\[
 |\mathcal C(\fc,\bS)|\ll_K L,\qquad
 \sum_{x\in\mathcal C(\fc,\bS)}\frac1{\nu(x)}
 \ll_K\frac{(1+\log L)^d}{\N\fc}.
\]
\end{lem}
\begin{proof}
A translate of the box of radii $\bS$ contains
$\ll_K 1+\nu(\bS)/\Delta$ points of any set satisfying
$\nu(x-x')\ge\Delta>0$ for distinct $x,x'$. Indeed, division by
$\bS$ separates the points by at least $(\Delta/\nu(\bS))^{1/n}$
in the sup norm. Take $\Delta=\N\fc$ by \eqref{dual}. Applying this bound with
$S_v$ replaced by $2^{-j_v}S_v$ shows that the box
$2^{-j_v-1}S_v<|x_v|\le2^{-j_v}S_v$ contributes $O_K(1/\N\fc)$
to the sum. For a nonempty box with all $j_v\ge0$ we have
$2^{\sum_v d_vj_v}\le L$, whence the second assertion.
\end{proof}

\subsection{Units and factorizations}
By Dirichlet's unit theorem every principal fractional ideal
has a generator $u$ with $|u_v|\as_K\nu(u)^{1/n}$ for all $v$.
We call such a generator balanced. A scaled product annulus
contains only $O_K(1)$ associates of any given element, since
their ratios are units in a fixed compact set. Multiplying
ideals in each class by a fixed integral ideal in the inverse
class and counting balanced generators by Lemma~\ref{latticecount}
gives
\begin{equation}\label{idealcount}
 \#\{\fa\subset\OO:0<\N\fa\le D\}\ll_K D \qquad(D\ge1).
\end{equation}

For fixed $k$ the number $\tau_k(\fa)$ of ordered factorizations
of $\fa$ into $k$ integral ideals satisfies
$\tau_k(\fa)\ll_{K,k,\eps}(\N\fa)^\eps$, by the usual divisor bound.
Likewise $Q/\phi(\fq)\ll_{K,\eps}Q^\eps$.

It follows that $y\ne0$ has $\ls1$ factorizations $y=u_1\cdots u_k$
with $u_i\in\fc_i$ in prescribed scaled annuli, provided
$\nu(y)/\prod_i\N\fc_i$ is bounded by a fixed power of $\AX$.
Indeed, each factorization gives
\[
 (y)(\fc_1\cdots\fc_k)^{-1}=\prod_i\bigl((u_i)\fc_i^{-1}\bigr).
\]
The ideals on the right determine the $u_i$ up to units.
The assertion now follows from the bound for associates and
extends by dyadic subdivision to boxes of polynomially bounded
normalized volume.

\subsection{Approximation and the conductor}
\begin{lem}\label{approx}
For every $z\in\Kl$ there is an $a\in K$ with $B_z(a)\ll_K\sqrt X$.
The minimum $B_*(z;\bR,I)=\min_{a\in K}B_z(a)$ is attained.
If $B=B_z(a)\le C\sqrt X$, then $B_*\as_{K,C} B$. For $0<S_v\le R_v$ and $Y=\nu(\bS)/\N I$ one has
\begin{equation}\label{monotone}
 (Y/X)B_*(z;\bR,I)\le B_*(z;\bS,I)\le B_*(z;\bR,I).
\end{equation}
\end{lem}
\begin{proof}
The lattice of pairs $(b,bz-c)$, $b\in\OO$, $c\in I^\vee$,
has covolume $1/\N I$ by \eqref{dual}. Choose $c_1>0$ so small
that $c_1^n<c_K^{-2}$, and then $C_1$ sufficiently large.
Minkowski's theorem gives a nonzero pair with
\[
 |b_v|\le C_1 X^{1/(2n)},\qquad |b_v z_v-c_v|\le c_1 X^{1/(2n)}/R_v .
\]
If $b=0$, then $\nu(c)\le c_1^n/(\sqrt X\N I)<\N I^\vee$,
contrary to \eqref{dual}. For $a=c/b$ the conductor divides $(b)$.
Consequently
\[
 B_z(a)\le\prod_v\max(|b_v|,R_v|b_vz_v-c_v|)^{d_v}
          \ll_K\sqrt X.
\]
A bound on $B_z(a)$ leaves only finitely many conductors $\fq$,
and for each $\fq$ confines $a$ to a bounded part of the lattice
$\fq^{-1}I^\vee$. Thus the minimum is attained.

If $a\ne a'$ have conductor norms $Q,Q'$, their difference belongs to $(\fq\fq')^{-1}I^\vee$. Consequently
\begin{equation}\label{sep}
 \nu(\bR(a-a'))\gg_K X/(QQ'),\qquad B_z(a)B_z(a')\gg_K X ,
\end{equation}
the first inequality by \eqref{dual}, the second since
$R_v|a_v-a'_v|\le2T_vT'_v$. Taking $a'$ to be a minimizer proves
the comparison with $B_*$. Finally each factor $\max(1,R_v|\eta_v|)$
decreases by a factor of at most $R_v/S_v$ on replacing $\bR$ by
$\bS$. Multiplication and minimization give \eqref{monotone}.
\end{proof}

\subsection{Residue coordinates}\label{coord}
For $0\ne u\in\fc$, we have $[u]_\fc\in G$ precisely when $((u)\fc^{-1},\fq)=\OO$.
At each prime of $\fq$ the elements $s_{\fc_i}$ generate
$\fc_i$ locally, so their product generates $\prod_i\fc_i$
locally. Thus, for fixed $\fc_i$,
\begin{equation}\label{coordinateproduct}
 [\textstyle\prod_i u_i]_{\prod_i\fc_i}
             =\kappa\prod_i[u_i]_{\fc_i}
\end{equation}
for a constant $\kappa\in G$. If $u,u'\in\fc$ have unit
coordinates, their coordinate ratio is the reduction of $u/u'$
in the local rings at the primes dividing $\fq$. We use this
local reduction for every $z\in K^\times$ of valuation zero
at those primes.

The pairing of $\fc/\fq\fc$ and $(\fq\fc)^\vee/\fc^\vee$
given by $\eK(u\gamma)$ is perfect by lattice duality.
Multiplication by $s_\fc$ identifies the second module with
$\fq^{-1}\fD^{-1}/\fD^{-1}$. When $\fq=\fq_I(a)$, the pairing
$(x,y)\mapsto\eK(a s_I xy)$ of $\OO/\fq$ with itself is
perfect as well. Indeed, if $\eK(a s_Ixy)=1$ for every
$y\in\OO$, then $a x s_I\in\fD^{-1}$. Since
$I=s_I\OO+\fq I$ and $a\fq I\subset\fD^{-1}$, this is
equivalent to $x\in\fq$.

\section{The large sieve and Poisson summation}
We shall use the large sieve both for $D$ and for the nonzero
frequencies in Poisson summation. The weighted estimate
\eqref{weightedquad} will control the middle zero frequency
in the mixed trace.
Fix $P\ge1$ and restrict the logarithmic frequencies to the grid
\[
 \Om(\bU)=\{\omega\in\Omega_{\R}(\bU):t\in P^{-1}\Z^d\},
 \qquad |\Om(\bU)|\ll_{K,P}\B .
\]
Addition of indices corresponds to multiplication of characters
on $\Ginf$. The logarithmic radii have period $2\pi P$. We
allow fixed enlargements of $\bU$ and, by homogeneity,
coefficients $|b_u|\ls1$ in \eqref{poly}.

\subsection{The large sieve at a fixed modulus}
For the classical large sieve see \cite{HuxLS,IK}.

\begin{lem}\label{samplelem}
Let $(x_j,u_j)\in G\times\Kl^\times$, with all $u_j$ in a fixed
product annulus. Suppose that $\nu(u_j-u_k)\ge\Delta>0$ whenever
$j\ne k$ and $x_j=x_k$. Then
\[
 \sum_{\omega\in\Om(\bU)}
 \left|\sum_j c_j\xi_\omega(x_j,u_j)\right|^2
 \ll(\B+Q/\Delta)\sum_j|c_j|^2 .
\]
\end{lem}
\begin{proof}
By Cauchy--Schwarz we may partition the annulus into $O(1)$ pieces
on which each logarithmic radius varies by less than half a period. Majorize
the cutoffs by Gaussians. Orthogonality forces equal residues and
real signs. Poisson summation in the remaining indices bounds the
kernel by
\[
 C_3\B\exp\left(-c_3\sum_v U_v^2|u_{jv}-u_{kv}|^2\right).
\]
Here the logarithmic and angular distances control the Euclidean
distance on each piece. The points $\bU u_j$ in a given residue
class are $\gg(\fvol\Delta)^{1/n}$ apart. Packing bounds each
row and column sum by $O(\B(1+(\fvol\Delta)^{-1}))$.
\end{proof}
For distinct $u,u'$ in \eqref{poly} with equal residues we have
$u-u'\in\fq\fc$, so $\nu((u-u')/\bS)\ge Q/L$. Taking $\Delta=Q/L$
and using Lemma~\ref{latticecount} gives
\begin{equation}\label{ms}
 \sum_{\omega\in\Om(\bU)}|D(\omega)|^2\ls\B+L,\qquad
 |D(\omega)|\ls\sqrt L.
\end{equation}
By \eqref{coordinateproduct} the same holds for products, with $L$
replaced by the product of the lengths. Collecting equal products
costs at most their maximum multiplicity $\ls1$ by Cauchy--Schwarz.
For congruence modulo $\fq/\fg$, taking $\Delta=Q/((\N\fg)L)$
gives the large sieve constant $\B+(\N\fg)L$.

\subsection{Poisson summation}
Let $\psi\in C_c^\infty(\Kl^\times)$ be supported in a fixed
product annulus and invariant under all real signs and complex
rotations. Define the smooth kernel
\[
 K_\psi(\omega)=\sum_{0\ne u\in\fc}
                 \psi(u/\bS)\xi_\omega([u]_\fc,u/\bS),
 \quad M=\nu(\bS)/\N\fc,\quad \fL=(\fq\fc)^\vee ,
\]
where $M\ge1$. Put
$h_\omega(y)=\psi(y)\vartheta_\omega(y)$ and
$\widehat h(\xi)=\int h(y)\eK(-\xi y)\dd y$. Poisson summation in the
individual residue classes, using
$\nu(\bS)/\operatorname{covol}(\fq\fc)=M/(c_K Q)$, gives
\begin{equation}\label{poisson}
 \begin{aligned}
 K_\psi(\omega)&=\frac{M}{c_K Q}\sum_{\gamma\in\fL}
        g_\chi(\gamma)\widehat h_\omega(\bS\gamma),\\
 g_\chi(\gamma)&=\sum_{x\in G}\chi(x)\eK(s_\fc\gamma x).
 \end{aligned}
\end{equation}
Write $K_\psi^0$ for the term with $\gamma=0$ and $K_\psi^*$ for
the remaining sum. Orthogonality and integration by parts in the
logarithmic radii give
\begin{equation}\label{zero}
 |K_\psi^0(\omega)|\ll_A
 M\ind_{\chi=1,\lambda=0,m=0}\prod_v(1+|t_v|)^{-A},
\end{equation}
where $\chi=1$ denotes the principal character.

The following form of Mellin inversion is useful because the
modulus of its coefficient is independent of the character.
\begin{lem}\label{lemma3.2}
For $y\in\Kl^\times$ there is an expansion
\begin{equation}\label{unitarity}
 \widehat h_\omega(y)
 =\nu(y)^{-1/2}\ol{\vartheta_\omega(y)}
  \int_{\R^d} c_\omega(w)\prod_v|y_v|^{iw_v}\dd w,
\end{equation}
where $|c_\omega(w)|$ is independent of $\omega$ and is
$\ll_{A,\psi}(1+|w|)^{-A}$ for every $A>0$.
\end{lem}
\begin{proof}
The trace Fourier transform preserves the sign characters and inverts the
angular characters. For $r=\exp(y')$, $y'\in\R^d$, put
$g(y')=\nu(r)^{1/2}h_\omega(r)$ and
$j(y')=\nu(r)^{1/2}\widehat h_\omega(r)$. Both are Schwartz for
fixed $\omega$. Fourier transformation takes the unitary dilation
by $e^a$ to that by $e^{-a}$, so Plancherel gives
\[
 \int g(y'+a)\ol{g(y')}\dd y'
   =\int j(y'-a)\ol{j(y')}\dd y'.
\]
The angular and sign integrals cancel. Fourier transformation in $a$
with kernel $\exp(-i\xi\cdot a)$ gives
$|\widehat j(\xi)|=|\widehat g(-\xi)|$. Since
$g(y')=g_0(y')\exp(it\cdot y')$ with $g_0\in C_c^\infty$ fixed,
inversion at $\xi=w-t$ gives \eqref{unitarity} with
$|c_\omega(w)|=(2\pi)^{-d}|\widehat g_0(-w)|$.
\end{proof}

\subsection{Dual sums with a fixed common divisor}\label{dualblocks}
For $\omega\in\Om(4\bU)$ and any fixed small $\delta>0$ truncate the nonzero terms to
\begin{equation}\label{truncate}
 0\ne\gamma\in\fL,\qquad |\gamma_v|\le \AX^\delta U_v/S_v\quad(\forall v).
\end{equation}
The error is $O_{A,\delta}(\AX^{-A})$ for every $A>0$. Indeed,
integration by parts gives
$|\widehat h_\omega(\bS\gamma)|\ll_j\prod_v(1+|S_v\gamma_v|/U_v)^{-j}$.
Since $\N\fL=1/(c_K^2 Q\N\fc)$, the box in \eqref{truncate} has
normalized volume $c_K^2\AX^{n\delta}\B/M$. Apply
Lemma~\ref{latticecount} on dyadic enlargements with $j$ large.

Split \eqref{truncate} into product annuli $H_v/2<|\gamma_v|\le H_v$ and fix
\[
 \fg=((\gamma)\fL^{-1},\fq),\quad G_0=\N\fg,\qquad
 J=\frac{\nu(\bH)}{\N(\fg\fL)},\qquad
 j_\gamma=\frac{\nu(\gamma)}{\N(\fg\fL)} .
\]
On nonempty blocks,
\begin{equation}\label{duallength}
 1\le j_\gamma\as J,\qquad G_0J\ll_K \AX^{n\delta}\B/M .
\end{equation}
There are $\ls1$ such blocks by the dyadic argument of
Lemma~\ref{latticecount} and the divisor bound. Choose a generator
$s$ of $\fg\fL/\fq\fL$ over $\OO/(\fq/\fg)$. Each $\gamma$ in
the block also generates this module, since
$(\gamma)\fL^{-1}+\fq=\fg$. Reduction on units is surjective, so
we can fix, independently of $\omega$, a lift $a_\gamma\in G$
such that $\gamma\equiv a_\gamma s\bmod\fq\fL$.
Its reduction modulo $\fq/\fg$ is unique. We have
\begin{equation}\label{gauss}
 g_\chi(\gamma)=\ol{\chi(a_\gamma)}g_\chi(s),\qquad
 |g_\chi(s)|^2\le Q\phi(\fq)/\phi(\fq/\fg)\le Q G_0 .
\end{equation}
The identity follows on replacing $x$ by $a_\gamma^{-1}x$.
By Section~\ref{coord} and Parseval,
\[
 \sum_{\gamma\in\fL/\fq\fL}|g_\chi(\gamma)|^2=Q\phi(\fq).
\]
The orbit of $s$ contributes $\phi(\fq/\fg)|g_\chi(s)|^2$,
and $\phi(\fq)/\phi(\fq/\fg)\le G_0$.

Define the dual polynomial of this block by
\[
 D_w^*(\omega)=\sum_{\gamma\ {\rm in\ block}}
 \frac{\prod_v|\gamma_v/H_v|^{iw_v}}{\sqrt{j_\gamma}}\,
 \ol{\xi_\omega(a_\gamma,\gamma/\bH)} .
\]
Insert \eqref{unitarity} in \eqref{poisson} and use the identity
in \eqref{gauss}. The factors depending on $\gamma$ now occur
only in $D_w^*$. Indeed
$\nu(\bS\gamma)=M G_0 j_\gamma/(c_K^2 Q)$, and hence
\[
 \frac{M}{c_K Q}\sqrt{QG_0}\,\nu(\bS\gamma)^{-1/2}
       =\sqrt{M/j_\gamma}.
\]
Taking absolute values at this stage bounds the contribution of
the block to $K_\psi^*(\omega)$ by
\begin{equation}\label{dualblock}
 C_{A,\psi}\sqrt M\int_{\R^d}
             (1+|w|)^{-A}|D_w^*(\omega)|\dd w .
\end{equation}
In particular the bound holds for imprimitive $\chi$ without
any change of conductor.

\subsection{Fourth moments and the quadratic trace}
For related mean values at differences of ordinates see
Heath-Brown \cite{HBlv}.
\begin{lem}\label{dualresults}
For the smooth kernel in \eqref{poisson} put
$D=M^{-1/2}K_\psi$, $D^0=M^{-1/2}K_\psi^0$ and
$D^*=M^{-1/2}K_\psi^*$. Then
\begin{equation}\label{fourth}
 \sum_{\Om(\bU)}|D^*|^4\ls\B,\qquad
 \sum_{\Om(\bU)} |D^0|\ll\sqrt M .
\end{equation}
Let $P_0$ be as in \eqref{poly}, with coefficients $\ls1$ and
length $N\le M$. For each fixed $\omega\in\Om(2\bU)$ we have
\begin{equation}\label{weightedquad}
 \sum_{\omega'\in\Om(2\bU)}
  |K_\psi^*(\omega-\omega')|^2 |P_0(\omega')|^2\ls M\B .
\end{equation}
In particular, for such a $P_0$, if $\W\subset\Om(\bU)$ has
$R$ elements and $|P_0|\ge V>0$ on $\W$, then
\begin{equation}\label{quad}
 \sum_{\omega,\omega'\in\W}
     |K_\psi^*(\omega-\omega')|^2\ls M\B R/V^2 .
\end{equation}
The lattice and scales of $P_0$ may be chosen independently of
those of $K_\psi$.
\end{lem}
\begin{proof}
The first moment of the zero part follows from \eqref{zero}.
For $M\le\sqrt\B$, applying \eqref{ms} to $D^2$ gives
$\sum_{\Om(\bU)}|D|^4\ls\B+M^2$. The fourth moment of $D^0$
is $O(M^2)$, so \eqref{fourth} holds in this range.

For $M>\sqrt\B$ apply Lemma~\ref{samplelem} to the conjugate
of $(D_w^*)^2$.
The product points lie in $(\fg\fL)^2$ and have length $J^2$.
Equal products of the labels $a_{\gamma_i}$ imply congruence
modulo $(\fq/\fg)(\fg\fL)^2$. We collect terms having both the
same point and the same label. There are $O(J^2)$ pairs of
weight $O(J^{-1})$, and a given product has $\ls1$ representations.
Thus the sum of the squares of the resulting coefficients is $\ls1$.
By \eqref{duallength} the large sieve constant is
\[
 \B+G_0J^2 \ll_K \B+\AX^{2n\delta}\B^2/(G_0M^2)
                 \ll_K \AX^{2n\delta}\B
\]
since $M>\sqrt\B$. H\"older's inequality in \eqref{dualblock},
with $A>d$, now gives the required bound on summing over the blocks
and letting $\delta$ be arbitrarily small.

To prove \eqref{weightedquad}, note that
$\ol{\xi_{\omega-\omega'}}=\ol{\xi_\omega}\xi_{\omega'}$ on
$\Ginf$. Thus in $D_w^*(\omega-\omega')P_0(\omega')$ the character
$\xi_{\omega'}$ acts on a product. For $u$ in the lattice $\fc_0$
of $P_0$,
\[
 \gamma u\equiv a_\gamma[u]_{\fc_0}s\,s_{\fc_0}
                \pmod{(\fq/\fg)(\fg\fL)\fc_0}.
\]
Thus equal labels imply congruence in the product lattice
$(\fg\fL)\fc_0$ modulo $\fq/\fg$. The length is $JN$ and the
squared coefficient norm is again $\ls1$. Consequently
\[
 \sum_{\omega'\in\Om(2\bU)}
   |D_w^*(\omega-\omega')P_0(\omega')|^2
 \ls\B+G_0JN\ll_K \AX^{n\delta}\B ,
\]
uniformly in $w$, since $N\le M$. Cauchy's inequality in
\eqref{dualblock} proves \eqref{weightedquad}. Restricting
$\omega'$ to $\W$, dividing by $V^2$ and summing over
$\omega\in\W$ gives \eqref{quad}.
\end{proof}

\section{The mixed cubic trace}\label{amplification}

\subsection{A preliminary large values estimate}
For a fractional ideal $\fh$, positive scales $\mathbf A$ and a
nonnegative smooth weight $\psi$ as in \eqref{poisson}, put
\[
 U_{\omega u}=\psi(u/\mathbf A)^{1/2}
             \xi_\omega([u]_\fh,u/\mathbf A)
\]
with rows in a finite subset of the grid and columns indexed by
$0\ne u\in\fh$ with $u/\mathbf A\in\operatorname{supp}\psi$.
Put $N=\nu(\mathbf A)/\N\fh$. By \eqref{poisson} the Gram matrix
$\mathsf G=UU^*=(K_\psi(\omega-\omega'))$ splits into Hermitian
matrices $\mathsf G^0+\mathsf G_1$ corresponding to zero and nonzero
frequencies. By \eqref{zero} and the row sum bound,
\begin{equation}\label{zeroop}
 \|\mathsf G^0\|_{\op}\ll N .
\end{equation}

\begin{lem}\label{elementary}
For a Dirichlet polynomial $P_0$ of any length $N\ge1$ with coefficients
$\ls1$ and $|P_0|\ge V>0$ on $\W\subset\Om(\bU)$, $|\W|=R$,
\[
 RV^2\ls N\qquad\text{or}\qquad RV^6\ls\B N .
\]
\end{lem}
\begin{proof}
Take $\psi=1$ on the coefficient support and restrict $U$ to $\W$.
The coefficient vector divided by $\sqrt N$ has squared norm $\ls1$
by Lemma~\ref{latticecount}. Applying $U$ and using \eqref{zeroop}
and \eqref{quad}, we obtain
\[
 RV^2\ls\|\mathsf G\|_{\op}\ll N+
 \left(\sum_{\omega,\omega'\in\W}
             |K_\psi^*(\omega-\omega')|^2\right)^{1/2}
 \ls N+(\B N R/V^2)^{1/2}.
\]
If the second term is the larger, squaring and cancelling $R$
gives $RV^6\ls\B N$.
\end{proof}

\subsection{A weighted trace estimate}
We state the trace estimate with the length $H$ of the
amplifier left free. Let $D$ be as in \eqref{poly}, with
$|b_u|\le1$ and $L\le\sqrt\B$. For $1\le H\le\sqrt\B/L$ put
\[
 \mathbf h=(H^{1/n})_v,\qquad J=LH,\qquad M=LJ .
\]
Form two Gram matrices as above, with the same rows $\Om(2\bU)$,
using fixed nonnegative smooth weights $\psi_J,\psi_M$ as in
\eqref{poisson}. Use $s_\fc$ for the first matrix and $s_\fc^2$
for the second. The parameters are
\[
 \begin{array}{c|ccc}
     &\text{lattice}&\text{scales}&\text{length}\\ \hline
 \Cmat=U_J U_J^* & \fc&\bS\mathbf h&J\\
 \Gram=U_M U_M^* & \fc^2&\bS^2\mathbf h&M .
 \end{array}
\]
Put $\Cmat_1=\Cmat-\Cmat^0$ and $\Amat=\Gram-\Gram^0$.
Let $w$ be a product of fixed smooth nonnegative cutoffs in $t_v/U_v$
and $m_v/U_v$, independent of $\chi,\lambda$, equal to one on
$\Om(\bU)$ and supported in $\Om(2\bU)$. For any complex sequence $s$ on $\Om(\bU)$,
extended by zero, write
\begin{equation}\label{weights}
 f_\omega=w(\omega)|D(\omega)|^2,\qquad
 \Fmat=\operatorname{diag}(f_\omega),\qquad
 \Tmat=\operatorname{diag}(s_\omega).
\end{equation}
Define
\begin{equation}\label{mixed}
 \mx=\tr(\Fmat\Amat\Tmat\Cmat\Tmat^*\Amat),\qquad
 \mx_*=\tr(\Fmat\Amat\Tmat\Cmat_1\Tmat^*\Amat).
\end{equation}

\begin{thm}\label{traceprop}
For every $1\le H\le\sqrt\B/L$ and every $s$ as above,
\begin{equation}\label{mixedgoal}
 \mx+|\mx_*|
 \ls \B^2 L\|s\|_2^2+J\B^{3/2}\|s\|_{4/3}^2 .
\end{equation}
The first trace is nonnegative. The norms use counting measure.
The grid parameter $P$ is fixed
and sufficiently large in terms of the support annuli.
\end{thm}

First consider the middle zero frequency. Set
$B_s=\Fmat^{1/2}\Amat\Tmat$. By cyclicity and the Hermitian
symmetry of $\Amat$,
$|\mx-\mx_*|=|\tr(\Cmat^0 B_s^*B_s)|\le
\|\Cmat^0\|_{\op}\tr(B_s^*B_s)$.
By \eqref{zeroop} and \eqref{weightedquad} with $P_0=D$ and $L\le M$,
\begin{equation}\label{midzero}
 |\mx-\mx_*|\ll J\sum_{\omega}|s_\omega|^2
    \sum_{\omega'\in\Om(2\bU)}|\Amat_{\omega\omega'}|^2|D(\omega')|^2
 \ls JM\B\|s\|_2^2 .
\end{equation}
Here $JM\B=J^2L\B\le\B^2L$. We prove the estimate for $\mx_*$
in Section~\ref{tracesection}, using Proposition~\ref{count}.

\subsection{Simultaneous amplification}
To apply Theorem~\ref{traceprop}, take
\begin{equation}\label{dyad}
 V\le |D(\omega)|<2V\quad(\omega\in\W\subset\Om(\bU)),\qquad
 |\W|=R\ge1,\qquad s_\omega=\ind_\W(\omega)D(\omega)/V.
\end{equation}
Thus $\|s\|_2^2\le4R$ and $\|s\|_{4/3}^2\le4R^{3/2}$.
Put $H_*=\sqrt\B/L$. We choose $H$ and a set $\mathcal H$
of elements of $\OO$ coprime to $\fq$ such that
\begin{equation}\label{lengths}
 1\le H\le H_*,\qquad H_*\ls H,\qquad J=LH,\qquad M=LJ,
\end{equation}
\begin{equation}\label{mult}
 H\ls|\mathcal H|\ll H,\qquad
 H^{1/n}\le |h_v|\le2H^{1/n}\quad(h\in\mathcal H,\ v\mid\infty).
\end{equation}
Let $N_*$ count the elements coprime to $\fq$ in this annulus
for $H=H_*$. Inclusion--exclusion gives
\[
 N_*=c H_*\phi(\fq)/Q+O_K\bigl(\tau_2(\fq)H_*^{1-1/n}\bigr),
 \qquad c=c(K)>0 .
\]
Indeed, writing each $\fd\mid\fq$ as a balanced multiple of a
fixed ideal in its class gives a fundamental cell of diameter
$O_K((\N\fd)^{1/n})$. The boundary of the annulus meets
$O_K(1+(H_*/\N\fd)^{1-1/n})$ such cells.
If $N_*\ge cH_*\phi(\fq)/(2Q)$, take $H=H_*$ and all these
elements, using $Q/\phi(\fq)\ls1$ and Lemma~\ref{latticecount}.
Otherwise $H_*^{1/n}\ll_K\tau_2(\fq)Q/\phi(\fq)\ls1$, and
$H=1$, $\mathcal H=\{1\}$ suffice.

Now choose $\psi_J,\psi_M$ equal to one on the scaled supports
of $hu$ and $huv$, respectively, for $h\in\mathcal H$ and
$u,v$ in the support of $D$. The required annuli are fixed.

On $\W$ let
\[
 \zeta_h(\omega)=\xi_\omega(h\bmod\fq,h/\mathbf h),\qquad
 d_h(\omega)=\zeta_h(\omega)D(\omega),\qquad
 p_h(\omega)=\zeta_h(\omega)D(\omega)^2 .
\]
The subscript $\W$ denotes the principal submatrix indexed by $\W$.
For some $K_1,K_2\ge1$ with $K_i\ls1$, we have the positive
semidefinite inequalities
\begin{equation}\label{tests}
 \sum_{h\in\mathcal H} d_hd_h^*\le K_1\Cmat_\W,\qquad
 p_hp_h^*\le K_2\Gram_\W\quad(h\in\mathcal H).
\end{equation}
Only the first inequality requires summation over $h$.
For its proof let $v_h$ have entry $b_u/\sqrt L$ at $hu$ and
zero elsewhere. Then $(U_Jv_h)|_\W=d_h$. Any position
can occur for $\ls1$ pairs $(h,u)$, by the factorization estimate
of Section~\ref{lattices}. Cauchy's inequality thus gives
\[
 \left\|\sum_h a_h v_h\right\|^2
 \ls \sum_h |a_h|^2\|v_h\|^2\ls \sum_h |a_h|^2 .
\]
It follows by duality that $\sum_h v_hv_h^*\le K_1\,\mathrm{Id}$.
Multiplication on the two sides by $U_J$ and $U_J^*$, followed
by restriction to $\W$, proves the first inequality.
For the second, fix $h$ and put $L^{-1}\sum_{huv=y} b_u b_v$
in position $y$. The same argument gives a squared norm $\ls1$.
The image under $U_M$ on $\W$ is $p_h$, since
$[huv]_{\fc^2}=h[u]_\fc[v]_\fc$ with our choice of generator.

\subsection{A lower bound}
We apply both inequalities in \eqref{tests} to the trace $\mx$
with the weights \eqref{dyad}.
\begin{lem}\label{lower}
Either $RV^4\ls M$ or
\[
 H(RV^4)^3\ls\mx .
\]
\end{lem}
\begin{proof}
The matrix $\Amat\Tmat\Cmat\Tmat^*\Amat$ is positive semidefinite.
Restricting its diagonal to $\W$, where $f_\omega\ge V^2$, and
using the support of $\Tmat$ and \eqref{tests}, we have
\begin{align*}
 K_1\mx
 &\ge K_1 V^2\tr(\Amat_\W\Tmat_\W\Cmat_\W
                         \Tmat_\W^*\Amat_\W)\\
 &\ge V^2\sum_{h\in\mathcal H}
                 \|\Amat_\W\Tmat_\W d_h\|^2
   =\sum_{h\in\mathcal H}\|\Amat_\W p_h\|^2 .
\end{align*}
The last equality uses $\Tmat_\W d_h=p_h/V$.

For each $h$ we deduce from \eqref{tests} and \eqref{zeroop} that
\[
 \langle\Amat_\W p_h,p_h\rangle
 \ge K_2^{-1}\|p_h\|^4-C_2 M\|p_h\|^2,\qquad
 \|p_h\|^2\ge R V^4 .
\]
If $RV^4\le2 C_2 K_2 M$, the first alternative holds.
Otherwise Cauchy--Schwarz gives
$\|\Amat_\W p_h\|^2\ge(4K_2^2)^{-1}(RV^4)^3$.
Use \eqref{mult} and sum in $h$.
\end{proof}

\section{Mean values at quotients of lattice points}\label{sectquot}

For a prime modulus $p$ over $\Q$ the model sum is
\[
 \sum_{\substack{0<|j|\le Z,\ 0<|k|\le ZL\\p\nmid jk}}
       |F(-j/k)|^2,\qquad
       F(x)=\sum_{\chi\bmod p}s_\chi\chi(x).
\]
A reduced fraction may occur many times, and so may a product
of two reduced fractions. When the common divisor is large we
fix it and the numerator before taking a fourth moment. This
leaves products of two denominators, whose multiplicities we
can bound by the divisor function.

On $\Ginf$ let $\dmu$ be counting measure on $G$ times
$\fvol\,\dd^\times u$, where $\dd^\times u=\dd u/\nu(u)$. Write
\[
 F_s(x,u)=\sum_{\omega\in\Om(\bU)}s_\omega\xi_\omega(x,u).
\]
Fix a product annulus $\mathcal D$ in $\Kl^\times$. If $g$ is
supported on $G\times\mathcal D$, or on a fixed power of this set,
put $\widehat g(\omega)=\int g(y)\ol{\xi_\omega(y)}\dmu(y)$.
On the full grid, with all $m$ and $t\in P^{-1}\Z^d$, we have
\begin{equation}\label{bessel}
 \sum_\omega|\widehat g(\omega)|^2\ll\B\|g\|_2^2,\qquad
 \int_{G\times\mathcal D}|F_s|^2\dmu\ll\B\|s\|_2^2 .
\end{equation}
Indeed, the logarithmic radii periodize modulo $2\pi P$ with
bounded overlap. The compact group has measure
$O_{K,P}(\phi(\fq)\fvol)$, so the first estimate follows by
orthogonality and the second by duality.

\begin{prop}\label{count}
Let $s$ be arbitrary on $\Om(\bU)$ and take $\fc,\bS,L$ as in
\eqref{poly}. Let $\fA$ be a nonzero fractional ideal. For positive scales $\bZ$ put $Z=\nu(\bZ)/\N\fA$.
Suppose $1\le L,Z\le\AX^{A_1}$ for some fixed $A_1$.
For $\fd\mid\fq$ put $D_0=\N\fd$ and
\begin{equation}\label{countdef}
 \begin{aligned}
 \mathcal I=\frac{D_0}{Q}
 \sum_{\substack{j\in\fA,\ |j|\le\bZ\\
          0\ne k\in\fA\fc,\ |k|\le\bZ\bS}}
 \int_{G\times\mathcal D}& |F_s(x,w)|^2
   \ind_{j+(k/s_\fc)x\equiv0\bmod\fd\fA}\\
 &{}\cdot\ind_{|j+(k/\bS)w|\le\bZ/\bU}\dmu(x,w).
 \end{aligned}
\end{equation}
The congruence is read locally at primes dividing $\fd$,
where $s_\fc$ generates $\fc$. Then
\begin{equation}\label{countbound}
 \mathcal I\ls
 Z^2L\|s\|_2^2+(\B+Z\sqrt\B)\|s\|_{4/3}^2.
\end{equation}
\end{prop}

\begin{proof}
Suppose $s\ne0$. We split the sum according to the norm of
the common divisor, at $C_*=\|s\|_{4/3}^2/\|s\|_2^2\ge1$.
Retain only pairs satisfying both restrictions in \eqref{countdef}
at some point of $G\times\mathcal D$.
If $j=0$, then $k\in\fd\fA\fc$ and $|k|\ll\bZ\bS/\bU$.
By Lemma~\ref{latticecount} there are $\ll ZL/(D_0\fvol)$ such
nonzero $k$, contributing $\ll ZL\|s\|_2^2$ by \eqref{bessel}.

\smallskip
\noindent\emph{Local reduction.}
For $jk\ne0$ subdivide $|k|$ into dyadic product annuli
$|k|\as\bK=\bZ\bS/\brho$, with $\rho_v\ge1$. Put
\[
 \mathbf r=\min(\brho,\bU),\qquad A=\nu(\mathbf r),\qquad
 D_1=\nu(\brho)\ge A .
\]
The restriction at infinity gives $|j|\ll\bZ/\mathbf r$.
Define integral ideals
\[
 \mathfrak j=(j)\fA^{-1},\quad \mathfrak k=(k)(\fA\fc)^{-1},
 \quad\fh=(\mathfrak j,\mathfrak k),\quad\fg=(\fh,\fd).
\]
Fix $\fg$ and a dyadic range $C\le\N\fh<2C$. Write
\[
 G_0=\N\fg,\quad \fm=\fd/\fg,\quad E=Q/\N\fm,\quad D_0/Q=G_0/E .
\]
We have $CA\ll Z$ since $\N\fh\le\N\mathfrak j$, and
$D_1\ll ZL$ since $\nu(k)\ge\N(\fA\fc)$. Hence the annulus,
$\fg$ and $C$ admit $\ls1$ choices in all.

At $\fp^e\Vert\fd$ choose a local generator $\alpha$ of $\fA$.
The congruence reads $j/\alpha+(k/(\alpha s_\fc))x\equiv0
\bmod\fp^e$. Since $x$ is a unit, the two valuations truncated
at $e$ agree. Their common value is $v_\fp(\fg)$. If it is $e$
there is no restriction at $\fp$. Otherwise divide out the common
power of a uniformizer. Thus
\begin{equation}\label{localred}
 (\mathfrak j,\fd)=(\mathfrak k,\fd)=\fg,\qquad
                    x\equiv-js_\fc/k\bmod\fm .
\end{equation}
The ratio is a unit at each prime of $\fm$. This argument needs
no coprimality of $\fg$ and $\fm$. There are $\phi(\fq)/\phi(\fm)\le E$
lifts to $G$, with all of $G$ allowed if $\fm=\OO$.

\smallskip
\noindent\emph{Small common divisor, $C\le C_*$.}
For $z=-j/k$ write $(z)\fc=\fa_z/\fb_z$ in lowest terms.
Then $\fa_z=\mathfrak j/\fh$ and $\fb_z=\mathfrak k/\fh$ are
prime to $\fm$, and $\N\fb_z\ll ZL/(CD_1)$.
There are $\ll C/G_0$ choices for $\fh$ by \eqref{idealcount}.
For fixed $z,\fh$, the ideal $(k)=\fh\fb_z\fA\fc$ is fixed.
Only $O_K(1)$ generators lie in its annulus, and $j=-kz$.
Hence $z$ occurs $\ll C/G_0$ times.

At a common point $(x,w)$ we have $|z\bS-w|\ll\brho/\bU$.
By \eqref{localred}, $zs_\fc\equiv z's_\fc\bmod\fm$ locally
at primes of $\fm$. Clearing denominators elsewhere gives
$(z-z')\fc\fb_z\fb_{z'}\subseteq\fm$. Thus for $z\ne z'$,
\[
 \nu((z-z')\bS)\ge\frac{(\N\fm)L}{\N(\fb_z\fb_{z'})}
              \gg\frac{(\N\fm)L}{(ZL/(CD_1))^2}.
\]
The box has volume scale $D_1/\fvol$. Packing as in
Lemma~\ref{latticecount} bounds the number of distinct fractions
by $O(1+EZ^2L/(\B C^2D_1))$. Including the multiplicity and
$D_0/Q$, we obtain from \eqref{bessel} a contribution
\[
 \ll\|s\|_2^2\left(\frac{\B C}{E}+\frac{Z^2L}{CD_1}\right)
 \ll\B\|s\|_{4/3}^2+Z^2L\|s\|_2^2 .
\]

\smallskip
\noindent\emph{Large common divisor, $C>C_*$.}
Fix $\fh$ and $j$. Since $0\ne j\in\fh\fA$ and
$|j|\ll\bZ/\mathbf r$, the total number of these choices is
$\ll(C/G_0)Z/(CA)=Z/(G_0A)$. Put
\[
 I=\fh\fA\fc,\qquad K_0=\nu(\bK)/\N I\as ZL/(CD_1).
\]
Keep only $k\in I$ in the chosen annulus with
$(\mathfrak j,\mathfrak k)=\fh$. Let $\mathcal E_k\subseteq G\times\mathcal D$
be the set cut out by both conditions in \eqref{countdef}. On this set
\begin{equation}\label{denlocal}
 x\equiv-js_\fc/k\bmod\fm,\qquad
 \left|(k/\bK)w+j\bS/\bK\right|\le\brho/\bU .
\end{equation}
In particular $\mu(\mathcal E_k)\ll EA$. Indeed $|(k/\bK)_v|\as1$,
and the admissible $w_v$ in the fixed annulus have diameter
$O(r_v/U_v)$.

By duality in the direct sum of $L^2(\mathcal E_k,\mu)$, even
when the sets overlap, we have
\begin{equation}\label{denfour}
 \sum_k\int_{\mathcal E_k}|F_s|^2\dmu
 =\sup_g|\langle F_s,g\rangle|^2
 \ll\|s\|_{4/3}^2\sup_g\bigl(\B\|g*g\|_2^2\bigr)^{1/2}.
\end{equation}
Here $g=\sum_k g_k$ with $g_k$ supported on $\mathcal E_k$ and
$\sum_k\|g_k\|_2^2\le1$. Indeed, apply H\"older to
$\langle F_s,g\rangle=\sum_\omega s_\omega\ol{\widehat g(\omega)}$
and use \eqref{bessel} on $G\times\mathcal D^2$ to get
\[
 \sum_\omega|\widehat g(\omega)|^4
 =\sum_\omega|\widehat{g*g}(\omega)|^2\ll\B\|g*g\|_2^2,
\]
where convolution is with respect to $\mu$.

At a point $(x,w)$ only pairs with
$(x,w)=(x_1x_2,w_1w_2)$, $(x_i,w_i)\in\mathcal E_{k_i}$,
can contribute to $g*g$. Group them by $y=k_1k_2$.
Each $y$ has $\ls1$ representations by Section~\ref{lattices},
since $\N((y)I^{-2})\ll K_0^2$. At every $\fp\mid\fm$ we have
$v_\fp(\mathfrak j)=v_\fp(\fh)=v_\fp(\fg)$ by \eqref{localred}.
Thus $js_\fc$ generates $I$ locally, and \eqref{denlocal} gives
\[
                y/(js_\fc)^2\equiv x^{-1}\pmod{\fm}
\]
at these primes. Hence $y-y'\in\fm I^2$ for two products at the
same point, since both lie in $I^2$ elsewhere. In particular
\[
         \nu((y-y')/\bK^2)\ge(\N\fm)/K_0^2\qquad(y\ne y').
\]
At infinity set $u_i=(k_i/\bK)w_i$. By \eqref{denlocal} each
$u_i$ lies in a fixed bounded set and within $\brho/\bU$ of the
same point $-j\bS/\bK$. At $v$ the diameter is therefore
$O(r_v/U_v)$, also when $\rho_v>U_v$. Since $w$ is fixed and
bounded away from zero, $y/\bK^2=u_1u_2/w$ lies in a box of
volume scale $A/\fvol$. Packing gives at most
$O(1+EA K_0^2/\B)$ distinct products.

Cauchy's inequality at each point, followed by Young's inequality
and $\|g_k\|_1^2\ll EA\|g_k\|_2^2$, now gives
\begin{align*}
 \|g*g\|_2^2
 &\ls (1+EA K_0^2/\B)\sum_{k_1,k_2}\|g_{k_1}*g_{k_2}\|_2^2\\
 &\ll EA(1+EA K_0^2/\B)\left(\sum_k\|g_k\|_2^2\right)^2 .
\end{align*}
Insert this in \eqref{denfour} and multiply by
$(D_0/Q)Z/(G_0A)=Z/(EA)$. The contribution is
\[
 \ls\|s\|_{4/3}^2
       \left(Z\sqrt{\frac{\B}{EA}}+\frac{Z^2L}{CD_1}\right)
 \ll Z\sqrt\B\|s\|_{4/3}^2+Z^2L\|s\|_2^2,
\]
since $EA,D_1\ge1$ and $\|s\|_{4/3}^2/C\le\|s\|_2^2$.
Summing the blocks proves \eqref{countbound}.
\end{proof}

\section{The trace estimate and the large values theorem}\label{tracesection}

\subsection{The three nonzero frequencies}
\begin{proof}[Proof of Theorem~\ref{traceprop}]
Since $\Amat$ is Hermitian,
$\mx=\|\Fmat^{1/2}\Amat\Tmat\Cmat^{1/2}\|_{\rm HS}^2\ge0$.
By \eqref{midzero} it remains to estimate $\mx_*$ for arbitrary
$s$ in \eqref{weights}. We may suppose $\|s\|_2=1$.

Fix a sufficiently small $\delta>0$ and truncate the three sums
over nonzero frequencies in \eqref{mixed} as in \eqref{truncate}. Set
\[
 \fL=(\fq\fc^2)^\vee,\qquad
 \bY=\frac{\AX^\delta\bU}{\bS^2\mathbf h},\qquad
 \bZ_0=\bS\bY .
\]
The frequencies $a,c$ from $\Amat$ and $b$ from $\Cmat_1$ satisfy
\begin{equation}\label{freqboxes}
 0\ne a,c\in\fL,\quad |a|,|c|\le\bY,\qquad
 0\ne b\in\fL\fc,\quad |b|\le\bZ_0 .
\end{equation}
Indeed $(\fq\fc)^\vee=\fL\fc$. Their normalized box volumes are
\begin{equation}\label{YandZ}
 Y=\frac{\nu(\bY)}{\N\fL}=c_K^2\AX^{n\delta}\frac{\B}{M},\qquad
 Z_0=\frac{\nu(\bZ_0)}{\N(\fL\fc)}=LY
             =c_K^2\AX^{n\delta}\frac{\B}{J}.
\end{equation}
The three differences of indices belong to $\Om(4\bU)$.
Since $|s_\omega|\le1$ and all other factors have polynomial growth,
the total truncation error is $O_{A,\delta}(\AX^{-A})$ for every $A>0$.

\smallskip
\noindent\emph{Summation over the three indices.}
For $y=(x,u)\in\Ginf$ write $F_f(y)=\sum_\omega f_\omega\xi_\omega(y)$
and take $F_s$ as in Section~\ref{sectquot}, with $f_\omega,s_\omega$ as in
\eqref{weights}. Inserting \eqref{poisson} in \eqref{mixed} gives
three pairs $y_i=(x_i,u_i)$. The sum over the three indices is
\begin{equation}\label{rowproduct}
 F_f(y_1/y_3) F_s(y_2/y_1)\ol{F_s(y_2/y_3)} .
\end{equation}
Indeed, the three kernels are evaluated at $\omega_1-\omega_2$,
$\omega_2-\omega_3$ and $\omega_3-\omega_1$, and the third weight
is $\ol{s_{\omega_3}}$. The first index ranges over the whole
support of $w$. The constant factor is $M^2J/(c_K Q)^3$, the
weight is $\psi_M(u_1)\psi_J(u_2)\psi_M(u_3)$, and the argument
of $\eK$ is
\begin{equation}\label{traceargument}
 s_\fc^2(a x_1+c x_3)+s_\fc b x_2
 -\bS^2\mathbf h(a u_1+c u_3)-\bS\mathbf h b u_2 .
\end{equation}

Put $y'=y_1/y_3=(x',w')$ and $y=y_2/y_3=(x,w)$. The product
\eqref{rowproduct} is independent of $y_3$. Since $u_1=w'u_3$ and
$u_2=wu_3$, the new measure is
\[
 \dd u_1\dd u_2\dd u_3=\nu(w')\nu(w)\nu(u_3)^2
     \dd^\times w'\dd^\times w\dd u_3 .
\]
The density is smooth on the fixed annuli in question.
Inclusion--exclusion in $x_3$ gives
\begin{equation}\label{ram}
 \sum_{x_3\in G}\eK\bigl(x_3(s_\fc^2(a x'+c)+s_\fc b x)\bigr)
  =\sum_{\substack{\fd\mid\fq\\
          a x'+c+(b/s_\fc)x\equiv0\bmod\fd\fL}}
     \N\fd\,\muk(\fq/\fd).
\end{equation}
Indeed, the coefficient of $x_3$ lies in $\fq^{-1}\fD^{-1}$.
Summation over $\fb/\fq$ for $\fb\mid\fq$ gives $Q/\N\fb$ if it
lies in $\fb^{-1}\fD^{-1}$ and zero otherwise. At $\fp\mid\fq$
we have $\fb^{-1}\fD^{-1}=\fd s_\fc^2\fL$ locally for $\fd=\fq/\fb$.
The congruence in \eqref{ram} is read only at $\fp\mid\fd$,
as in \eqref{countdef}.

At infinity the coefficient of $-u_3$ in \eqref{traceargument}
is $\bS^2\mathbf h(aw'+c+(b/\bS)w)$. The integral in $u_3$ is
bounded, and repeated integration by parts makes it negligible
unless
\begin{equation}\label{inflin}
 |a w'+c+(b/\bS)w|\le\bY/\bU .
\end{equation}
Here the factor $\AX^\delta$ in $\bY$ allows the saving of any
fixed power of $\AX$.

Only now do we take absolute values. Bound
$2|F_s(y/y')F_s(y)|$ by $|F_s(y/y')|^2+|F_s(y)|^2$.
In the first term make the change
\[
                 (y',y,a,c)\longmapsto(y'^{-1},y/y',c,a).
\]
Haar measure is invariant, and $|F_f(y'^{-1})|=|F_f(y')|$ since $f$ is real.
The expressions on the left of the two restrictions are divided by
$x'$ and $w'$, respectively. The former is a unit and the latter
is bounded away from zero. Choose a fixed product annulus $\mathcal D$
containing $w,w',w/w',1/w'$ on the original support. Enlarging
the right side of \eqref{inflin} by a constant factor gives,
up to a negligible error,
\begin{equation}\label{tripleupper}
 \begin{aligned}
 |\mx_*|\ll \frac{M^2J}{\B^2}
 \sum_{\fd\mid\fq}\frac{D_0}{Q}\sum_{a,b,c}
 \iint_{(G\times\mathcal D)^2} &|F_f(y')|\,|F_s(y)|^2\\[-2pt]
 &{}\cdot\ind_{\rm fin}\ind_{\rm inf}\dmu(y')\dmu(y).
 \end{aligned}
\end{equation}
Here $D_0=\N\fd$, the frequencies satisfy \eqref{freqboxes}, and the
indicators impose \eqref{ram} and the enlarged \eqref{inflin}.
The normalization is $Q^{-3}D_0\fvol^{-2}=\B^{-2}D_0/Q$.

\smallskip
\noindent\emph{The unrestricted index.}
Let $\mathcal U_0$ consist of the elements in the support of
\eqref{poly} with unit residue coordinate. For $y'=(x',w')\in G\times\mathcal D$
and $A_0>0$, expansion of $|D|^2$ in the full sum defining $F_f$ gives
\begin{equation}\label{rowkernel}
 |F_f(x',w')|\ll \frac{\B}{L}
 \sum_{u,v\in\mathcal U_0}
 \ind_{x'=[v]_\fc/[u]_\fc}
 \ind_{|w'-v/u|\le C_4\AX^\delta/\bU}
 +O_{A_0,\delta}(\AX^{-A_0}).
\end{equation}
Indeed, at $(x'[u]_\fc/[v]_\fc,w'u/v)$, orthogonality gives
the stated residue condition, a factor $\phi(\fq)\le Q$ and
equality of signs. Choose $P$ large enough in terms of $\mathcal D$
and the support of $D$ that all logarithmic radii of $w'u/v$ lie
in $(-\pi P,\pi P)$. Poisson summation in $m,t$ bounds
the remaining kernel, for every $A>0$, by
\[
 C_{A,P}\prod_{\rho\mid\infty}
 U_\rho^{d_\rho}(1+U_\rho|(w'u/v)_\rho-1|)^{-A}.
\]
Here the distance in the angular coordinate is taken modulo $2\pi$.
This proves \eqref{rowkernel}. For each $u,v$ the indicated subset
of $G\times\mathcal D$ has $\mu$-measure
$\ll\fvol\prod_{\rho\mid\infty}\min(1,\AX^\delta/U_\rho)^{d_\rho}\le\AX^{n\delta}$.

\smallskip
\noindent\emph{Reduction to the quotient estimate.}
Put
\begin{equation}\label{collapse}
 \fA=\fL\fc,\qquad j=a v+c u\in\fA,\qquad
                 k=b u\in\fA\fc\setminus\{0\}.
\end{equation}
For any lift of $x'$ in \eqref{rowkernel} we have $v-ux'\in\fq\fc$,
so that $a(v-ux')\in\fq\fA\subseteq\fd\fA$.
Multiplication of the congruence in \eqref{ram} by $u$ now gives
$j+(k/s_\fc)x\equiv0\bmod\fd\fA$. At infinity we use the identity
\[
 j+(k/\bS)w=u\{aw'+c+(b/\bS)w\}+a(v-uw').
\]
By \eqref{inflin} and \eqref{rowkernel} the right side is
$\ll\AX^\delta\bZ_0/\bU$ in absolute value. Also
$|j|\ll\bZ_0$ and $|k|\ll\bZ_0\bS$. Thus the conditions in
\eqref{countdef} hold with $\bZ=C_5\AX^\delta\bZ_0$ and
\begin{equation}\label{Zbig}
 Z=C_5^n\AX^{n\delta}Z_0
   =C_5^n c_K^2\AX^{2n\delta}\B/J,\qquad C_5\geq 1.
\end{equation}

For fixed $(j,k)$ there are $\ls1$ choices of $(b,u)$, since
$k\ne0$ and $\nu(k)/\N(\fL\fc^2)\ll L^2Y$. For each of the $O(Y)$
choices of $c$, discard $j=cu$ since $av\ne0$. Otherwise
$av=j-cu$ has $\ls1$ factorizations, as $\nu(j-cu)/\N(\fL\fc)\ll LY$.
Both counts use Section~\ref{lattices} and the annuli for $u,v$.
This includes $j=0$. The errors in \eqref{tripleupper} and \eqref{rowkernel}
remain negligible after summation. Integrating first in $y'$ and
applying Proposition~\ref{count} gives, for any fixed $A_0>0$,
\begin{align*}
 |\mx_*|
 &\ls\AX^{n\delta}\frac{M^2J}{\B^2}\,\frac{\B}{L}\,
              Y\sum_{\fd\mid\fq}\mathcal I + \AX^{-A_0}\\
 &\ls \AX^{O_K(\delta)}J^2
       \bigl(Z^2L\|s\|_2^2+(\B+Z\sqrt\B)\|s\|_{4/3}^2\bigr).
\end{align*}
Here \eqref{YandZ} and $M=LJ$ give
$(M^2J/\B^2)(\B/L)(\B/M)=J^2$. By \eqref{Zbig},
$J^2 Z^2\ll\AX^{4n\delta}\B^2$ and
$J^2 Z\sqrt\B\ll\AX^{2n\delta}J\B^{3/2}$.
Since also $J^2\B\le J\B^{3/2}$, we obtain
\[
 |\mx_*|\ls \AX^{O_K(\delta)}
     \bigl(\B^2L\|s\|_2^2+J\B^{3/2}\|s\|_{4/3}^2\bigr).
\]
Choose $\delta$ sufficiently small for each $\eps$ and restore the
norms by homogeneity. Now \eqref{midzero} and
$\mx+|\mx_*|\le|\mx-\mx_*|+2|\mx_*|$ give \eqref{mixedgoal}.
\end{proof}

\subsection{Large values on the frequency grid}
Assume \eqref{dyad}. Lemma~\ref{lower} gives either
\begin{equation}\label{bigdiag}
 RV^4\ls M\le\sqrt\B L
\end{equation}
or $H(RV^4)^3\ls\mx$. In the latter case apply
Theorem~\ref{traceprop} with $\|s\|_2^2\le4R$ and
$\|s\|_{4/3}^2\le4R^{3/2}$. Dividing by $HR$ and using $J=LH$
gives
\[
 (RV^6)^2\ls \frac{\B^2 L^2}{J}+\B^{3/2}L\sqrt R .
\]
Only the first term depends on $J$, and it decreases with $J$.
By \eqref{lengths} we have $\sqrt\B\ls J\le\sqrt\B$, whence
\begin{equation}\label{mixedresult}
 (RV^6)^2\ls\B^{3/2}L(L+\sqrt R).
\end{equation}
For $R\le L^2$, \eqref{mixedresult} gives $RV^6\ls\B^{3/4}L$.
For $R>L^2$
it gives $R^{3/2}V^{12}\ls\B^{3/2}L$, or $RV^8\ls\B L^{2/3}$.
Since $L^2\le\B$, \eqref{ms} applied to $D^2$ gives $RV^4\ls\B$.
Thus for $R>L^2$ we obtain
\[
 RV^6\ls\B\min\{V^2,L^{2/3}V^{-2}\}\le\B L^{1/3}.
\]

If \eqref{bigdiag} holds and $V\le\B^{1/8}$, then
$RV^6\ls\B^{3/4}L$. For $V>\B^{1/8}$ apply
Lemma~\ref{elementary} to $D^2$ at length $L^2$. Either
$RV^4\ls L^2$, giving the first term of \eqref{lvbound},
or
\[
 RV^6\ls \B L^2/V^6\le\B^{1/4}L^2\le\B^{3/4}L .
\]
This proves \eqref{lvbound} on one level. For $|D|\ge V$ apply
the bound to the levels $2^jV\le|D|<2^{j+1}V$, $j\ge0$.
After division by $(2^jV)^6$ each term is summable, and we may
take the minimum after summation.

\subsection{Separated frequencies}
\begin{proof}[Completion of the proof of Theorem~\ref{lv}]
For $\omega=(\chi,\lambda,m,t)$ let
$t^0=P^{-1}\lfloor Pt\rfloor$ coordinatewise and
$\omega^0=(\chi,\lambda,m,t^0)$. The rounded indices belong to
$\Om(2\bU)$ with bounded multiplicity. To allow for the displacement,
choose $C_6\ge1$ bounding all $|\log|u_v/S_v||$ on the support.
For $j\in\Z_{\ge0}^d$ let $D_j$ be the polynomial obtained by
multiplying $b_u$ by $\prod_v(\log|u_v/S_v|/C_6)^{j_v}$.
Expanding in powers of $t-t^0$, whose coordinates are at most one
in absolute value, we find
\[
 |D(\omega)|\le\sum_j c_j|D_j(\omega^0)|,\qquad
 c_j=C_6^{|j|}/j!.
\]
The coefficients of $D_j$ have modulus at most one. Put
$p_j=2^{-d-|j|}$, so $\sum_jp_j=1$. For each $\omega\in\W$ some
$j$ satisfies $|D_j(\omega^0)|\ge Vp_j/c_j$. Summing the grid
estimate gives \eqref{lvbound}, since $\sum_j(c_j/p_j)^a<\infty$
for $a=4,6,8$. Bounded multiplicity in each box of side $1/P$
with fixed discrete part suffices.

For $V\le\B^{1/8}$ the term $L^2 V^2$ is at most
$\B^{3/4}L$. If $R\gg L$ and this term dominates the bound,
$RV^4\ls L^2$ yields $RV^6\ls L^3 R^{-1/2}
\ll L^{5/2}\le\B^{3/4}L$. Thus we may omit the first term as asserted.
Using $\min\{V^2,L^{2/3}V^{-2}\}\le L^{1/3}$ gives
\eqref{lvshort}. A fixed enlargement of one $U_v$ allows
$L\ll\sqrt\B$ in the theorem, with a corresponding change in
the implied constants.
\end{proof}

\subsection{The fifth moment}\label{comparison}
\begin{cor}\label{fifth}
Under the length, coefficient and separation assumptions of
Theorem~\ref{lv},
\begin{equation}\label{fifthmoment}
 \sum_{\omega\in\W}|D(\omega)|^5\ll_\eps(2\B)^\eps
 \left(L^{5/2}+\B^{7/8}L^{1/2}+\B L^{1/6}\right).
\end{equation}
The same bound holds on $\Omega_{\R}(\bU)$ with counting measure in
$\chi,\lambda,m$ and Lebesgue measure in $t$.
In particular the right side at $L=\B^{2/5}$ is
$O_\eps(\B^{43/40+\eps})$.
\end{cor}
\begin{proof}
On a level $V\le |D|<2V$ of cardinality $R$, \eqref{ms} applied
to $D^2$ and the rounding argument give $RV^4\ls\B$.
If $L^2V^2$ dominates in \eqref{lvbound}, then
$RV^5\ls L^2V\ll L^{5/2}$. Otherwise
\[
 RV^5=(RV^4)^{1/2}(RV^6)^{1/2}
 \ls\B^{1/2}(\B^{3/4}L+\B L^{1/3})^{1/2}.
\]
There are $O(\B)$ points. Discard values below $(2\B)^{-1}$ and
sum dyadically to obtain \eqref{fifthmoment}. Averaging over
translates of $\Z^d$ gives the integral bound.
\end{proof}

We compare two other approaches to \eqref{intro5}. Assume first that
$L(1/2+it,\chi)\ll_\eps(q(2+|t|))^\eps$ for all Dirichlet characters.
For a nonnegative $\psi\in C_c^\infty(0,\infty)$ equal to one
on $[1,2]$, Mellin inversion and a shift to $\Re s=1/2$ give,
for $|\tau|\le2T$,
\[
 \left|\sum_{m\ge1}\psi(m/L)\chi(m)m^{i\tau}\right|
 \ll_{\psi,\eps}\ind_{\chi=\chi_0}L(1+|\tau|)^{-2}
                    +(qT)^\eps\sqrt L .
\]
The pole at $1+i\tau$ gives the first term. In the Gram matrix
of the rows $(\psi(m/L)^{1/2}\chi(m)m^{it})_m$ at $R$ separated
pairs with $|D|\ge V$, these terms have row sums $O(L)$.
Since $\sum_{L<m\le2L}|b_m|^2/L\ll1$, we obtain
$RV^2\ll_\eps L+R(qT)^\eps\sqrt L$. At $L=(qT)^{2/5}$ we can
absorb the second term for $V\ge L^{1/4+\delta}$ with fixed
$\delta>0$. The critical height $V=L^{3/16}$ lies below this range.

Now take $q=1$ and $L=T^{2/5}$ unconditionally. Suppose $|D|\as V$
at $R$ separated ordinates in $[-T,T]$. Put $N=L^2=T^{4/5}$.
The coefficients of $LD^2$ are $\ls1$ by the divisor bound.
Split $(N,4N]$ at $2N$. At each ordinate one piece has modulus
$\gg\sqrt N V^2$. Translating the ordinates by a twist and applying
\cite[Theorem~1.1]{GM} to each piece gives
\[
 R\ls NV^{-4}+(N^{8/5}+TN^{2/5})V^{-8}
   \ll L^2V^{-4}+T^{33/25}V^{-8}.
\]
Since $RV^4\ls T$ and $V\ll\sqrt L$, this gives
\[
 RV^5\ls L^{5/2}+\min\{TV,T^{33/25}V^{-3}\}\ll T^{27/25}.
\]
Dyadic summation and averaging over translates of $\Z$ give the
exponent $27/25$. At $V=T^{2/25}$, where the minimum is largest,
this argument gives $R\ls T^{68/100}$ and Theorem~\ref{lv} gives
$R\ls T^{67/100}$.

\subsection{Five factors modulo an ideal}\label{finite}
For a function $F$ on $G$ write
$\widehat F(\chi)=\sum_{x\in G}F(x)\ol{\chi(x)}$.
We allow the five variables to run over different fractional ideals.

\begin{cor}\label{five}
For $1\le i\le5$ let $u_i\in\fc_i$ have unit residue coordinate
and lie in a product annulus $|u_{iv}|\as S_{iv}$, where
$\nu(\bS_i)/\N\fc_i=Q^{2/5}$. Let $b_i(u_i)$ be arbitrary
complex numbers of modulus at most one, and let $e_i$ be fixed
nonzero integers. If $\max_\chi|\widehat F(\chi)|\le\sqrt Q$, then
\begin{equation}\label{finitefive}
 \left|\sum_{u_1,\ldots,u_5} b_1(u_1)\cdots b_5(u_5)
 F\left(\prod_{i=1}^5 [u_i]_{\fc_i}^{e_i}\right)\right|
 \ll_\eps Q^{63/40+\eps}.
\end{equation}
The constant may also depend on $K$, the annuli and the $e_i$.
\end{cor}
\begin{proof}
Put $D_i(\chi)=Q^{-1/5}\sum_{u_i}b_i(u_i)\chi([u_i]_{\fc_i})$.
Taking $U_v=1$ and the trivial infinite character in
Corollary~\ref{fifth} gives $\sum_\chi|D_i(\chi)|^5\ls Q^{43/40}$.

For fixed $e\ne0$ the fibres of $\chi\mapsto\chi^e$ have size
$\ls1$. Indeed the kernel has the same size as the $|e|$-torsion
of $G$. At $\fp\nmid e$ there are at most $|e|$ roots of
$X^{|e|}=1$ modulo any power of $\fp$, by simple lifting. At
$\fp\mid e$ put $b=v_\fp(e)$. There are at most $(\N\fp)^{2b+1}$
roots modulo $\fp^a$, trivially if $a\le2b+1$. Otherwise two
roots in the same class modulo $\fp^{b+1}$ agree modulo $\fp^{a-b}$,
since the divided difference has valuation $b$. Each of at most
$(\N\fp)^{b+1}$ classes thus gives at most $(\N\fp)^b$ roots.
The assertion follows by the divisor bound.
Fourier inversion and H\"older now bound the left side by
\[
 \frac{Q^{3/2}}{\phi(\fq)}
       \prod_{i=1}^5\left(\sum_\chi |D_i(\chi^{e_i})|^5\right)^{1/5}
 \ls Q^{1/2+43/40}=Q^{63/40}.
\]
\end{proof}

Conversely, take $e_i=1$ and five copies of $D$. Choosing the
phases of $\widehat F(\chi)$ separately gives the supremum
$Q^{3/2}\phi(\fq)^{-1}\sum_\chi |D(\chi)|^5$ in \eqref{finitefive}.
Thus the uniform estimate for this class of $F$ is equivalent,
up to $Q^\eps$, to the finite fifth moment.

If $\psi$ is a primitive additive character modulo $\fq$, we can take
\[
 F(x)=Q^{-(r-1)/2}
 \sum_{\substack{x_1,\ldots,x_r\in G\\x_1\cdots x_r=x}}
 \psi(x_1+\cdots+x_r),\qquad r\ge1 .
\]
The transform is $Q^{-(r-1)/2}$ times the $r$-th power of a
Gauss sum of modulus at most $\sqrt Q$ by \eqref{gauss}, since
$\psi$ generates the additive dual and hence $\fg=\OO$.
For $r=1$, $K=\Q$, $\fq=(p)$ and $\psi(x)=e(ax/p)$ this gives
\eqref{introfinite} once $2L<p$. The remaining primes are
absorbed in the constant. For $r\ge2$ we obtain normalized
hyper-Kloosterman sums. For bilinear estimates exploiting the
geometry of these and other trace functions see \cite{KMS,FKMS}.

For prime moduli, Shparlinski \cite{Shp} treats
weighted monomials in arbitrarily translated intervals. Our
intervals in \eqref{introfinite} lie at distance comparable with
their length from zero. In this range, grouping two variables
against three gives residue sums of squared $\ell^2$ norms
$\ls p^{4/5}$ and $\ls p^{7/5}$ by the divisor bound. The matrix
$(F(xy))_{x,y\in G}$ has norm $\max_\chi|\widehat F(\chi)|$,
giving the bound $p^{8/5+\eps}$ quoted in the introduction.

For a closer comparison apply Chen, Gupta and Li
\cite[Theorem~1.1]{CGL} with $q=q_1=p$, $T=1$ to the square
of one polynomial. For nonprincipal characters, all primitive,
the length is $N\as p^{4/5}$ and the unnormalized height is
$\gg\sqrt N V^2$ up to divisor losses, after dyadic subdivision.
Their estimate for the count is
\[
 R\ls NV^{-4}+(p^{1/2}N+p^{4/3}+pN^{2/5})V^{-8}
     \ll NV^{-4}+p^{4/3}V^{-8}.
\]
Together with $RV^4\ls p$ this gives
$RV^5\ls NV+\min(pV,p^{4/3}V^{-3})\ll p^{13/12}$.
The principal character contributes $O(p)$ to the fifth moment.
Inversion as above gives $p^{1/2+13/12+\eps}=p^{19/12+\eps}$
by this argument.

\subsection{A fifth moment for Hecke characters}
Let $\Xi$ run over unitary Hecke characters of finite conductor
dividing $\fq$. On principal ideals prime to $\fq$ write
$\Xi((x))=\chi(x)\vartheta_\omega(x)$, with $\chi$ evaluated by
local reduction. Normalize $\Xi$ by $\sum_v t_v=0$.
Write $\omega(\Xi,\tau)$ for the parameters of $\Xi\N^{i\tau}$,
so the logarithmic frequencies are $t+\tau(d_v)_v$.

\begin{cor}\label{heckefifth}
For $L=\B^{2/5}$ and arbitrary $|a_\fa|\le1$ we have
\[
 \sum_{\Xi\ \mathrm{normalized}}
 \int_{\omega(\Xi,\tau)\in\Omega_{\R}(\bU)}
 \left|\frac1{\sqrt L}\!
       \sum_{\substack{L<\N\fa\le2L\\(\fa,\fq)=\OO}}
           a_\fa\Xi(\fa)(\N\fa)^{i\tau}\right|^5\dd\tau
 \ll_{K,\eps} (2\B)^{43/40+\eps}.
\]
\end{cor}
\begin{proof}
Fix $(\chi,\lambda,m)$. Differences of the normalized $t$ pair
with the logarithms of units in $2\pi\Z$. They lie in a fixed
lattice in $\sum_v t_v=0$, since the unit logarithms span
$\{y:\sum_vd_vy_v=0\}$. Equal principal parameters give at most $h_K$
characters, where $h_K$ is the class number. For fixed $0\le u<1$
take $\tau\in u+\Z$. Projection along $(d_v)_v$ shows that each
unit cube contains $O_K(1)$ parameter vectors, counted with multiplicity.

Split the ideals into classes. For each class take an integral ideal
$\fc$ prime to $\fq$ in the inverse class, by weak approximation.
Choose one balanced generator $x$ of each $\fa\fc$. Then
$x/(L\N\fc)^{1/n}$ lies in a fixed product annulus. Since
$\chi(x)=\chi(s_\fc)\chi([x]_\fc)$, the normalized sum for this
class is \eqref{poly} up to a factor of modulus one.
Partition the vectors into $O_K(1)$ separated sets by colouring
the unit cubes modulo $3$ and separating points in each cube.
Apply Corollary~\ref{fifth}, sum over the classes by H\"older's
inequality and integrate over $u$.
\end{proof}

\section{From the prime sum to Dirichlet polynomials}
To prove Corollary~\ref{main}, take $\AX=X$ large. Suppose first
that $W$ is supported in a fixed product annulus, with arbitrary
interval restrictions at the real places. Then $\N((x)I^{-1})\as X$.
We may impose $((x)I^{-1},\fq)=\OO$ at a cost $O_{K,C,W}(\log^2(2X))$.
Indeed, the powers of each $\fp\mid\fq$ of norm $\ll X$ have total
von Mangoldt weight $O(\log(2X))$, and each admits $O_K(1)$ choices
of $x$ in the annulus.

\subsection{Convolution on ideals}
Write $*$ for convolution on integral ideals, $\delta$ for its
identity, $\ind$ for the constant function one, $\ell=\log\N$
and $\mu=\muk$. Choose $w=(C_7X)^{1/6}$ so that all norms
in the annulus are at most $w^6$. Put
$\mu_w(\fa)=\mu(\fa)\ind_{\N\fa\le w}$. For $\N\fa\le w^6$,
Heath--Brown's identity \cite{HB} gives
\begin{equation}\label{hb}
 \la(\fa)=\sum_{j=1}^6(-1)^{j-1}\binom6j
    (\mu_w^{*j}*\ind^{*(j-1)}*\ell)(\fa).
\end{equation}
Indeed, $\delta-\mu_w*\ind$ vanishes up to norm $w$, so its
sixth convolution power vanishes up to norm $w^6$. Expand
this power and convolve with $\la$, using $\ind*\la=\ell$.

Insert a smooth dyadic partition $\sum_{L=1,2,4,\ldots}\psi(t/L)=1$
for $t\ge1$, with $\operatorname{supp}\psi\subset[1/2,2]$, in each
norm in \eqref{hb}. This gives $\ls1$ boxes of at most twelve
factors, with $L_i\ge1$ and $\prod_iL_i\as X$. Each factor is
smooth, possibly with a logarithm, or has length $\ll X^{1/6}$.

\subsection{Ideal classes and the unit group}
Fix the classes of the ideal factors $\fa_i$, and choose
integral ideals $\fc_i$ in the respective inverse classes.
Since $\prod_i[\fc_i]=[I]$, there is a $\gamma_0\in K^\times$
with $\gamma_0\prod_i\fc_i=I$. Choose generators $u_i$ of
$\fa_i\fc_i$. With these generators fixed, each $x$ with
$(x)I^{-1}=\prod_i\fa_i$ has a unique expression
\begin{equation}\label{elementidentity}
 x=\gamma_0\epsilon\prod_i u_i,\qquad \epsilon\in\OO^\times .
\end{equation}
To use smooth weights on $u_i$, put
\[
 l(u)=\left(\log|u_v|-n^{-1}\log\nu(u)\right)_v,\qquad
 \mathcal H=\{y:\sum_v d_v y_v=0\}.
\]
There is a nonnegative $\rho\in C_c^\infty(\mathcal H)$ with
\begin{equation}\label{unitpart}
 \sum_{\epsilon\in\OO^\times}\rho(l(\epsilon u))=1
 \qquad(u\in\Kl^\times).
\end{equation}
Indeed, take a nonnegative smooth function of compact support,
positive on a closed fundamental parallelepiped, and divide by
the sum of its translates over all units, counting torsion.
In rank zero take $\rho=1/|\OO^\times|$.

Replacing $u_i$ by an associate permutes the sum over $\epsilon$
in \eqref{elementidentity}. Thus by \eqref{unitpart} we may sum
independently over $0\ne u_i\in\fc_i$ with weight $\rho(l(u_i))$.
For $S_{iv}=(L_i\N\fc_i)^{1/n}$ each $u_i/\bS_i$ lies in a fixed
annulus. The support of $W$ requires
\[
 |\gamma_{0v}\epsilon_v|\prod_i S_{iv}\as R_v\quad(v\mid\infty).
\]
Ratios of admissible units lie in a fixed compact set, leaving
$O_K(1)$ choices uniformly in $\bR$. We retain $\epsilon$ in
$\eK(zx)$. By \eqref{coordinateproduct},
\[
 [x]_I=\kappa\prod_i[u_i]_{\fc_i},\qquad
 \kappa=\bigl[\gamma_0\epsilon\prod_i s_{\fc_i}\bigr]_I\in G .
\]

\subsection{The finite Fourier coefficients}
For $[x]_I\in G$ we have $\eK(ax)=\eK(a s_I[x]_I)$.
The coefficient of $\chi\in\widehat G$ satisfies
\begin{equation}\label{addgauss}
 \left|\frac1{\phi(\fq)}\sum_{y\in G}
        \ol{\chi(y)}\eK(a s_I y)\right|
 \le \frac{\sqrt Q}{\phi(\fq)}\ls Q^{-1/2}.
\end{equation}
Indeed, let $g(b)=\sum_{y\in G}\ol{\chi(y)}\eK(a s_I b y)$.
For $b\in G$ we have $|g(b)|=|g(1)|$. By Parseval and
Section~\ref{coord}, $\sum_{b\bmod\fq}|g(b)|^2=Q\phi(\fq)$.

\subsection{The archimedean coefficients}
We first suppose that $W$ is smooth. Put $u=x/\bR$.
Choose $P$ large enough that the logarithmic radii on the support
of $W$, and those of all the products $x/\bR$ in the retained
boxes of \eqref{elementidentity}, lie in $(-\pi P,\pi P)^d$.
We may thus extend $W(u)\eK(\bR\eta u)$ periodically without
altering any value required in the sum. With $\dd\varpi_P$ the
probability Haar measure on the product of the sign groups,
circles and logarithmic coordinates modulo $2\pi P$, put
\[
 c_W(\lambda,m,t)=
 \int W(u)\eK(\bR\eta u)\ol{\vartheta_\omega(u)}\,\dd\varpi_P(u).
\]

\begin{lem}\label{stationarylem}
For every $A>0$ the Fourier coefficient $c_W(\lambda,m,t)$
satisfies
\begin{equation}\label{stationary}
 |c_W(\lambda,m,t)|\ll_{A,W}\nu(\bT)^{-1/2}
 \prod_v\left(1+\frac{|t_v|+|m_v|}{T_v}\right)^{-A}.
\end{equation}
For fixed $A$ and fixed support, the implied constant depends on only finitely many derivatives of $W$.
\end{lem}
\begin{proof}
First take a product weight. At a real place let $u_v=\pm e^p$.
For $T_v>1$, the exponent is $ig(p)$ with
$g(p)=\pm2\pi R_v\eta_v e^p-t_vp$. Since $|g''(p)|\as T_v$,
the second derivative estimate gives $O(T_v^{-1/2})$.
At a complex place put $u_v=e^{p+i\alpha}$. For $T_v>1$ we have
\[
 g(p,\alpha)=4\pi T_v e^p\cos(\alpha+\alpha_0)-t_vp-m_v\alpha,
 \qquad \alpha_0=\arg\eta_v.
\]
The map $T_v^{-1}\nabla g$ is a translate of
$4\pi e^p(\cos(\alpha+\alpha_0),-\sin(\alpha+\alpha_0))$.
It is injective modulo $2\pi$ in $\alpha$ and its Jacobian has
modulus $(4\pi e^p)^2\as1$. For $|t_v|+|m_v|\ll T_v$, the set
$|\nabla g|\le rT_v$ has area $O(r^2)$. Use this with
$r=T_v^{-1/2}$. On the remaining dyadic ranges
$|\nabla g|\as rT_v$, the cutoffs have derivatives $O_j(r^{-j})$.
Two integrations by parts with $\nabla g/|\nabla g|^2$ give
$O(r^2(T_vr^2)^{-2})$ per range, hence $O(T_v^{-1})$ in all.

If $|t_v|+|m_v|$ exceeds a sufficiently large multiple of $T_v$,
repeated integration by parts in the variable with the larger
frequency gives the asserted decay. When $T_v=1$ and the
frequencies are bounded we use the trivial estimate.
For a general smooth $W$, multiply its Fourier series by a
product of fixed local cutoffs equal to one on its support.
A shift of the frequencies by $h$ increases the right side of
\eqref{stationary} by at most a fixed power of $1+|h|$, which
is absorbed by the decay of the Fourier coefficients of $W$.
\end{proof}

\subsection{Intervals at the real places}
Fix the real signs. In the coordinate $p_v=\log|x_v/R_v|$,
intersect each interval with a fixed interval containing the
support and convolve its indicator with a smooth probability
kernel of compact support and width $X^{-3}$. Distinct points
in the box differ in this coordinate by $\gg X^{-1}$. Indeed,
by \eqref{dual} the product of their scaled coordinate differences,
counted with the local degrees, is at least $1/X$ and the remaining
coordinates are bounded. Thus only $O(1)$ points are affected by
the smoothing at each endpoint, at a cost $O(\log(2X))$.

For the resulting weight, including $\eK(\bR\eta u)$, we have
\begin{equation}\label{endpointdecay}
 |c(\lambda,m,t)|\ll\nu(\bT)^{-1/2}
 \prod_v\left(1+\frac{|t_v|+|m_v|}{T_v}\right)^{-d_v}.
\end{equation}
The smoothed indicator has uniformly bounded variation.
At a real place with $|t_v|\ll T_v$ use the second derivative
estimate if $T_v>1$, and the trivial estimate otherwise. For
larger $|t_v|$ the derivative $g'(p)$ is monotone and has
modulus $\as |t_v|$, giving $O(|t_v|^{-1})$. The complex places
and the passage to a general smooth multiplier are as in
Lemma~\ref{stationarylem}. Frequencies exceeding $X^5$ in any
coordinate contribute $O_A(X^{-A})$ for every $A>0$, by repeated
integration by parts, since derivatives of order $j$ of the
integrand before the Fourier twist are $O_j(X^{3j})$.

\subsection{Reduction to products of Dirichlet polynomials}
For either choice of weight, group the remaining frequencies into dyadic ranges
\begin{equation}\label{frequency}
 H_v\le1+\frac{|t_v|+|m_v|}{T_v}<2H_v,\qquad
 U_v=2H_vT_v,\qquad \B=2^n B\nu(\bH).
\end{equation}
By \eqref{addgauss} and \eqref{endpointdecay} the coefficients are
$\ls B^{-1/2}/\nu(\bH)$. For fixed classes and a fixed unit,
\eqref{elementidentity} gives
\[
 \xi_\omega([x]_I,x/\bR)
 =\xi_\omega\left(\kappa,\gamma_0\epsilon\prod_i\bS_i/\bR\right)
    \prod_i\xi_\omega([u_i]_{\fc_i},u_i/\bS_i).
\]
The first factor has modulus one. The sum in $u_i$ is now
$\sqrt{L_i}D_i(\omega)$, where $D_i$ is of the form \eqref{poly}
with coefficients $\ls1$. Each smooth factor is a linear
combination of $O(1)$ normalized kernels of Lemma~\ref{dualresults},
with coefficients $O(\log(2X))$, since
\[
 l(u_i)=l(u_i/\bS_i),\qquad
 \log\N((u_i)\fc_i^{-1})=\log L_i+\log\nu(u_i/\bS_i).
\]
As $\prod_i\sqrt{L_i}\as\sqrt X$, we obtain
\begin{equation}\label{reduce}
 |S_I(W;z,\bR)|\ls 1+\sqrt{X/B}
   \sum_{\rm boxes}\sum_{\bH}\frac1{\nu(\bH)}
      \sum_{\omega\in\Om(2\bH\bT)}\left|\prod_i D_i(\omega)\right|.
\end{equation}
Here $W$ may include the original interval restrictions.
There are $\ls1$ choices of the boxes, including classes and
units, and $\ls1$ choices of $\bH$.

\section{Mean values of products}\label{product}

To estimate \eqref{reduce} we take
\begin{equation}\label{schedule}
 \Bup=\max\{X^{16/35},\min(B,\sqrt X)\},\qquad
 b=\log_X\Bup,\qquad c=\tfrac45-\tfrac34 b .
\end{equation}
The two terms in \eqref{fine} coincide at $B=X^{16/35}$. We
choose $c$ so that the second moment bound \eqref{balanced}
matches the desired estimate. Thus
\[
 \tfrac{17}{40}\le c\le\tfrac{16}{35}\le b\le\tfrac12,\qquad
 \Bup^{1/2}X^{(1-c)/2}=\Bup^{7/8}X^{1/10}=:Z_0 .
\]

\begin{lem}\label{productbound}
Let $U_v\ge1$ and $\B=Q\nu(\bU)\le X^{A_1}$, with $A_1$ fixed,
and $E_*=\max(1,\B/\Bup)$. For each product in \eqref{reduce},
\[
 \mathcal M=\frac1{E_*}\sum_{\omega\in\Om(\bU)}
              \left|\prod_iD_i(\omega)\right|\ls Z_0 .
\]
\end{lem}
\begin{proof}
If $\B<\Bup$, enlarge one side of the box until $\B=\Bup$.
This leaves $E_*=1$ and cannot decrease the sum. We may thus
give each point mass $1/E_*=\Bup/\B$. The total mass is
$O(\Bup)$ and the second moment of a product of length $N$
is $\ls\Bup+N$ by \eqref{ms}.

\smallskip
\noindent\emph{Two groups.}
Put $x_i=\log L_i/\log(\prod_j L_j)$. Then $\sum_i x_i=1$ and
$L_i\as X^{x_i}$. If a subset has exponent sum $u\in[c,1-c]$,
Cauchy's inequality gives
\begin{equation}\label{balanced}
 \mathcal M\ls(\Bup+X^u)^{1/2}(\Bup+X^{1-u})^{1/2}
 \ll \sqrt X+\Bup^{1/2}X^{(1-c)/2}\ll Z_0 .
\end{equation}
Here we used $\sqrt X\le Z_0$.

Suppose one or two factors have exponent sum at least $1-c$.
Separate the zero frequency of each chosen smooth factor.
By \eqref{fourth} its first absolute moment is $\ls\sqrt{L_i}$,
so terms containing a zero frequency contribute $\ls\sqrt X$
by the trivial bounds on the other factors. For the remaining
terms use H\"older's inequality with exponents $4,4,2$, inserting
the constant $1$ if only one factor was chosen. Each fourth
moment is $\ls\Bup$, by \eqref{fourth} for a smooth factor with
the zero frequency removed, and by \eqref{ms} for the square of
a factor of length $\ll X^{1/6}$. The remaining product has
length $\ll X^c\le\Bup$. Hence $\mathcal M\ls\sqrt X+\Bup\ll Z_0$.

\smallskip
\noindent\emph{Grouping the shorter factors.}
We may now assume that no subset sum lies in $[c,1-c]$ and
that all single exponents and pair sums are less than $c$.
Since $2c<1$, there are at least five factors. Order them by
$x_1\le\cdots\le x_k$. While $k>5$ and $x_1+x_2+x_k<c$, combine
the two shortest factors and reorder. This preserves the bound
on pair sums and introduces no new subset sums. The coefficients
remain $\ls1$ by Section~\ref{lattices}, up to a common factor
$\chi(\kappa)$ of modulus one by \eqref{coordinateproduct}.
We reach either $k=5$ or
\begin{equation}\label{stopped}
              k\ge6,\qquad x_1+x_2+x_k>1-c .
\end{equation}

We may discard points where some $|D_i|<X^{-100}$ by the
total mass bound and $|D_i|\ls\sqrt{L_i}$. On any one of the
remaining $\ls1$ simultaneous dyadic ranges $\W$, put
\[
 V_i\le |D_i|<2V_i,\qquad R=|\W|/E_*,\qquad Z=R\prod_iV_i .
\]
For an index set $A$ write $L_A=\prod_{i\in A}L_i$ and
$V_A=\prod_{i\in A}V_i$. Whenever $\sum_{i\in A}x_i<c$, the
second moment gives $RV_A^2\ls\Bup$. Apply Lemma~\ref{elementary}
to the product over $A$ at the $E_*R$ points of $\W$.
If the first alternative holds, the second moment on the
complement gives
\[
 Z^2=(RV_A^2)(RV_{A^c}^2)\ls L_A(L_{A^c}+\Bup)\ll X,
\]
since $b + c = 4/5 + b/4 < 1$.
We may therefore assume, on dividing the second alternative by
$E_*$, that for every such $A$
\begin{equation}\label{both}
              RV_A^2\ls\Bup,\qquad RV_A^6\ls\Bup L_A .
\end{equation}

\smallskip
\noindent\emph{Six or more factors.}
Put $l=k-2$. By \eqref{stopped} every set $A$ of $l-1$ of the
first $l$ indices has exponent sum less than $c$, since its
complement contains $k$ and two further indices. Interpolation
in \eqref{both} with $p=2l/(l-1)$ gives
$RV_A^p\ls\Bup L_A^{(p-2)/4}$. Multiply these $l$ inequalities
and take the $2l$-th root. Each index occurs $l-1$ times, whence
\[
 R^{1/2}\prod_{i\le l}V_i
       \ls\Bup^{1/2}\left(\prod_{i\le l}L_i\right)^{1/(4l)}.
\]
Summing $\sum_{i\in A}x_i<c$ over the $l$ choices of $A$
gives $(l-1)\sum_{i\le l}x_i<lc$. Using the second
moment on the last pair we get
\[
 Z\ls\Bup X^{c/(4(l-1))}\le\Bup X^{c/12}\le Z_0 ,
\]
since $1/10-b/8-c/12=1/30-b/16>0$.

\smallskip
\noindent\emph{Five factors.}
First suppose $R\le\sqrt{\Bup}$. Apply the second inequality
of \eqref{both} to the three pairs among $1,2,3$, and the
first to $\{4,5\}$. This gives
\[
 Z^2\ls\Bup\,R^{1/2}\Bup^{1/2}(L_1L_2L_3)^{1/3}
       \ll\Bup^{7/4}X^{1/5}=Z_0^2,
\]
since $L_1L_2L_3\ll X^{3/5}$.

Suppose now that $R>\sqrt{\Bup}$ and $Z>Z_0$. For each $i$
partition the other four indices into two pairs. Their second
moments give $Z\ls\Bup V_i$ and their lengths have product
$\ll X^{2c}$. Hence
\begin{equation}\label{feedback}
 \frac{Z_0}{\Bup}\ls V_i,\qquad L_i\gg X^{1-2c}.
\end{equation}
Together these inequalities give
\[
 \Bup^{1/4} V_i^{-2}
 \ls \Bup^{9/4} Z_0^{-2}
 =\Bup^{1/2}X^{-1/5}=X^{(1-2c)/3}\ll L_i^{1/3}.
\]
For $i\le3$ we have $L_i^2\le L_4L_5\ll X^c\le\Bup$ and
$E_*R\gg L_i$. Thus Theorem~\ref{lv}, in the form noted at
the end of its proof, applies without the term $L_i^2V_i^2$.
Dividing by $E_*$ and using $\B^{3/4}/E_*\le\Bup^{3/4}$ gives
\[
 RV_i^6\ls\Bup^{3/4}L_i+\Bup L_i^{2/3}V_i^{-2}
          \ls\Bup^{3/4}L_i .
\]
Finally \eqref{bridge} and the second moment for $D_4D_5$ give
\[
 Z^6\ls\Bup^{21/4}L_1L_2L_3\ll\Bup^{21/4}X^{3/5}=Z_0^6 .
\]
Summation over the levels proves the lemma.
\end{proof}

\subsection{Smooth weights and real intervals}
\begin{proof}[Proof of \eqref{fine} for the von Mangoldt weight]
For the frequency box \eqref{frequency},
$E_*\ll_{K,C}\nu(\bH)$ by
\eqref{schedule}. This cancels the denominator in \eqref{reduce}.
Lemma~\ref{productbound} now gives
\begin{equation}\label{restore}
 |S_I(W;z,\bR)|\ls\sqrt{X/B}\,X^{1/10}\Bup^{7/8}
           \ll X/\sqrt B+X^{3/5}B^{3/8}.
\end{equation}
For $B<X^{16/35}$ we used $X^{1/10}\Bup^{7/8}=\sqrt X$.
For weights supported in a fixed annulus the bound is uniform
in the real intervals and depends on only finitely many
derivatives of the smooth weight.

For general $W$ split each $|x_v|/R_v$ smoothly into dyadic annuli,
enlarging the top annulus by a fixed factor to keep $\bS\le\bR$.
By \eqref{dual}, $Y=\nu(\bS)/\N I\gg1$ on nonempty boxes, leaving
$O((1+\log X)^d)$ choices with uniform derivative bounds.
For bounded $Y$ there are $O_K(1)$ points. Otherwise apply \eqref{restore}
with an approximant minimizing $B_z(a)$ at scale $\bS$. By Lemma~\ref{approx},
\begin{equation}\label{smaller}
 \frac{Y}{\sqrt{B_*(z;\bS,I)}}\le
 \frac{\sqrt{XY}}{\sqrt{B_*(z;\bR,I)}} .
\end{equation}
By \eqref{monotone}, $Y^{3/5}B_*(z;\bS,I)^{3/8}\le X^{3/5}B^{3/8}$.
Rescaling preserves the interval conditions. Summing over the
annuli and applying Lemma~\ref{approx} proves \eqref{fine}.
\end{proof}

\section{Complex rectangles and prime weights}

\subsection{Averages over translated frequencies}
Fourier inversion replaces $z$ by $z+t/\bR$. We control the first
term of \eqref{fine} on average over $t$, allowing rectangles of
arbitrary aspect ratio.
\begin{lem}\label{moving}
Put $B=B_*(z;\bR,I)$ and $B(t)=B_*(z+t/\bR;\bR,I)$. Let $\mathcal T$ be a
product box for $t\in\Kl$ centered at zero, with real half-widths
$L_{vj}\ge1$, $1\le j\le d_v$, in orthonormal coordinates within each place.
Then
\begin{equation}\label{average}
 \frac1{|\mathcal T|}\int_{\mathcal T} B(t)^{-1/2}\dd t\ls B^{-1/2}.
\end{equation}
\end{lem}
\begin{proof}
Group the minimizers $a'$ for $z+t/\bR$ into dyadic ranges
\[
 \N\fq'\as D,\qquad
 \max(1,|R_v(z_v-a'_v)+t_v|)\as Y_v,\qquad
 P_0=\nu(\mathbf Y),\quad B'=DP_0.
\]
Take lower dyadic endpoints, so $B'\le B(t)\ll_K B'$.
There are $\ls1$ ranges by Lemma~\ref{approx}. The part with
$B(t)\ge B$ contributes at most $B^{-1/2}$ to the average.
For each range with $B'<B$ it suffices to bound the proportion
of admissible $t$ by $O_K((B'/B)^{1/2})$.

Put $A_v=\max(1,\max_j L_{vj}/Y_v)$ and $A=\prod_v A_v^{d_v}$.
Since $\max(1,R_v|z_v-a'_v|)\ll Y_v A_v$, using $a'$ as an
approximant to $z$ gives
\begin{equation}\label{ratioAB}
 B\le B_z(a')\ll_K DP_0 A=B'A .
\end{equation}

By \eqref{ratioAB} we may choose $1\le\rho_v\le A_v$ with
$\prod_v\rho_v^{d_v}=\min(A,B/B')\as_K B/B'$.
Partition $\mathcal T$ into cells of side lengths
$\asymp\min(L_{vj},\rho_vY_v)$. Within each cell the points
$\bR(a'-z)$ lie in a translated box of radii $O(\rho_vY_v)$
and have separation $\gg_K X/D^2$ in product norm by \eqref{sep}.
The volume scale is
\[
 \prod_v(\rho_vY_v)^{d_v}\ll_K B/D\ll_K X/D^2 ,
\]
since $D\le B'\le B\ll_K\sqrt X$. Packing as in
Lemma~\ref{latticecount} gives $O_K(1)$ centers per cell.

For each center the admissible $t_v$ lie in a ball of radius
$O(Y_v)$. If $\rho_v>1$, at least one side at $v$ has length
$\as\rho_vY_v$. Even for a thin rectangle at a complex place
the proportion of the cell occupied is therefore
\[
 \ll_K\prod_v\rho_v^{-1}
 \le \left(\prod_v\rho_v^{d_v}\right)^{-1/2}
 \ll_K (B'/B)^{1/2},
\]
since $d_v\le2$. Summing over the cells and then the dyadic
ranges proves \eqref{average}.
\end{proof}

\subsection{Removal of the smoothing}
\begin{proof}[Proof of \eqref{sharp} for the von Mangoldt weight]
In the scaled coordinates convolve $\ind_{\mathcal R}$ with
a smooth probability kernel of compact support and radius
$s=X^{-3}$. By \eqref{dual}, the projections of distinct points
in a fixed enlarged box are separated at each $v$ by
$\gg_K X^{-1/d_v}$. A boundary strip of width $O(s)$ can therefore
contain only $O_K(1)$ points at a real endpoint and $O_K(\sqrt X)$
along a complex edge. The error is $O_K(\sqrt X\log(2X))$,
irrespective of the boundary conventions.

Insert a smooth function $\Psi$ of compact support equal to one
on the enlarged box. If $\Phi_s$ denotes the smoothed indicator,
Fourier inversion gives
\[
 S_I(\Psi\Phi_s;z,\bR)=
 \int_{\Kl}\widehat{\Phi_s}(t)\,
          S_I(\Psi;z+t/\bR,\bR)\dd t .
\]
In orthonormal coordinates dual to the sides, the interval factors
and the smooth kernel give
\begin{equation}\label{boxkernel}
 |\widehat{\Phi_s}(t)|\ll_A(1+s|t|)^{-A}
                         \prod_{v,j}(1+|t_{vj}|)^{-1}.
\end{equation}
At a complex place the trace pairing introduces only a reflection
and a factor two. Applying \eqref{fine} at a minimizing approximant
for $z+t/\bR$ and using $B(t)\ll_K\sqrt X$, we find
\[
 |S_I(\Psi;z+t/\bR,\bR)|\ls X B(t)^{-1/2}+X^{63/80}.
\]
By \eqref{boxkernel} the integral over $|t|>X^5$ is negligible.
Split each real coordinate at modulus one and dyadically thereafter.
On each resulting box the weight is $\ll1/|\mathcal T|$, where
$\mathcal T$ is the box with the same upper bounds on the absolute
values and center zero. Lemma~\ref{moving} bounds the integral of
the first term on each box by $O_\eps(X^{1+\eps}/\sqrt{B_*(z;\bR,I)})$.
Summation and Lemma~\ref{approx} prove \eqref{sharp}. We may
incorporate a fixed smooth multiplier in $\Psi$.
\end{proof}

\subsection{Prime weights}
\begin{proof}[Completion of the proof of Corollary~\ref{main}]
By \eqref{idealcount} there are $O_K(\sqrt X\log(2X))$ proper
prime powers of norm $\ll X$. Each $\fp^jI$ has $\ls1$ generators
in the box by dyadic subdivision, giving a total $\ls\sqrt X$.

To remove $\log\N\fp$ from the sum over primes, return to a
dyadic annulus of scale $\bS$ and put $u=x/\bS$,
$Y=\nu(\bS)/\N I$. On this annulus $\N\fp=Y\nu(u)$.
For large $Y$ the multiplier $1/\log(Y\nu(u))$, cut off smoothly
on a fixed enlargement of the annulus, has uniformly bounded
derivatives. For \eqref{sharp}, intersect each rescaled rectangle with a
fixed bounding rectangle in its own axes and include the
multiplier in $\Psi$. Apply the estimates at scale $\bS$ with
a minimizing approximant. Bounded $Y$ costs $O_K(1)$ per box.
Summing as in \eqref{smaller} proves the assertions for primes.
\end{proof}

\subsection*{Declaration}
OpenAI's ChatGPT proposed the
statements of Theorem~\ref{traceprop} and Corollary~\ref{five}
and the proof of Proposition~\ref{count} with the numerator fixed.
It helped simplify Sections~4.3, 6.2 and~9.1. It also assisted with
Corollary~\ref{heckefifth}, the grouping in Section~\ref{product},
literature searches, drafting and a pre-submission review of the
proofs.

\end{document}